\pdfoutput=1
\documentclass[3p,sort]{elsarticle}

\usepackage[hidelinks]{hyperref}
\usepackage{amsmath,amssymb,amsthm}
\usepackage{mathtools}
\usepackage{stmaryrd}
\usepackage{accents}
\usepackage{subfig}
\usepackage{booktabs}
\usepackage{epstopdf}
\usepackage[utf8]{inputenc}
\usepackage{longtable}
\usepackage{arydshln}
\usepackage{xcolor}

\newtheorem{theorem}{Theorem}[section]

\theoremstyle{definition}

\theoremstyle{remark}
\newtheorem{remark}[theorem]{Remark}

\newcommand{\jump}[1]{\ensuremath{\left\llbracket #1 \right\rrbracket}}
\newcommand{\geom}{\textrm{geo}}
\newcommand{\geo}[1]{\ensuremath{\left\{\hspace*{-3pt}\left\{#1\right\}\hspace*{-3pt}\right\}^\geom}}

\newcommand\spacevec[1]{\accentset{\,\rightarrow}{#1}}

\newcommand\statevec[1]{\mathbf #1}

\newcommand\acclrvec[1]{\accentset{\,\leftrightarrow}{#1}}
\newcommand\bigstatevec[1]{\acclrvec{{\mathbf #1}}}

\newcommand\mmatrix[1]{\underbar{#1}}

\newcommand\dS{\,\operatorname{dS} }

\newcommand\ent{\varepsilon}
\newcommand\ext{\textrm{ext}}
\newcommand\energy{\mathcal{E}}

\newcommand\TMat{\mmatrix{T}}
\newcommand\SMat{\mmatrix{S}}
\newcommand\invSMat{\mmatrix{S}^{-1}}
\newcommand\MMat{\mmatrix{M}}

\newcommand\invMMatT{\mmatrix{M}^{-T}}
\newcommand\NMat{\mmatrix{N}}
\newcommand\IMat{\mmatrix{I}}
\newcommand\PMat{\mmatrix{P}}
\newcommand\AMat{\mmatrix{A}}
\newcommand\IMinus{\IMat^{-}}
\newcommand\IPlus{\IMat^{+}}

\newcommand\AxMat{\mmatrix{A}_1}
\newcommand\AyMat{\mmatrix{A}_2}
\newcommand\CMat{\mmatrix{C}}
\newcommand\KxMat{\mmatrix{K}_1}
\newcommand\KyMat{\mmatrix{K}_2}
\newcommand\BLin{\mmatrix{B}_{\mathrm{lin}}}
\newcommand\DOne{\mmatrix{D}_1}
\newcommand\DTwo{\mmatrix{D}_2}
\newcommand\BMat{\mmatrix{B}}

\newcommand\LambMat{\mmatrix{$\Lambda$}}
\newcommand\LambPlus{\LambMat^{+}}
\newcommand\LambMinus{\LambMat^{-}}
\newcommand{\absLambM}{|\LambMinus|}
\newcommand{\sqrtLambM}{\sqrt{\absLambM}}
\newcommand{\absLambMExt}{|\LambMinus_{\ext}|}

\newcommand\Wvec{\statevec{W}}
\newcommand\Wplus{\Wvec^{+}}
\newcommand\Wminus{\Wvec^{-}}
\newcommand\WminusExt{\Wvec^{-}_{\ext}}

\newcommand\Uvec{\statevec{U}}
\newcommand\Vvec{\statevec{V}}
\newcommand\Uext{\statevec{U}_{\ext}}
\newcommand\zvec{\statevec{z}}
\newcommand\zext{\zvec_{\ext}}

\newcommand\Gvec{\statevec{G}}

\newcommand\hext{h_{\ext}}
\newcommand\Hext{H_{\ext}}

\newcommand\cext{c_{\ext}}

\newcommand\vnext{v_n^{\ext}}
\newcommand\vtext{v_{\tau}^{\ext}}

\usepackage{lineno}
\usepackage{etoolbox}
\newcommand*\patchAmsMathEnvironmentForLineno[1]{%
  \expandafter\let\csname old#1\expandafter\endcsname\csname #1\endcsname
  \expandafter\let\csname oldend#1\expandafter\endcsname\csname end#1\endcsname
  \renewenvironment{#1}%
     {\linenomath\csname old#1\endcsname}%
     {\csname oldend#1\endcsname\endlinenomath}}%
\newcommand*\patchBothAmsMathEnvironmentsForLineno[1]{%
  \patchAmsMathEnvironmentForLineno{#1}%
  \patchAmsMathEnvironmentForLineno{#1*}}%
\AtBeginDocument{%
\patchBothAmsMathEnvironmentsForLineno{equation}%
\patchBothAmsMathEnvironmentsForLineno{align}%
\patchBothAmsMathEnvironmentsForLineno{flalign}%
\patchBothAmsMathEnvironmentsForLineno{alignat}%
\patchBothAmsMathEnvironmentsForLineno{gather}%
\patchBothAmsMathEnvironmentsForLineno{multline}%
}

\journal{Journal of Computational Physics}

\newcommand{\orcid}[1]{\href{https://orcid.org/#1}{\includegraphics[width=10pt]{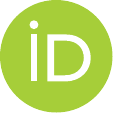}}}

\numberwithin{equation}{section}

\begin{document}

\begin{frontmatter}

\title{Provably stable open boundaries for shallow water flows over variable bathymetry}

\author[liu]{Andrew R. Winters\corref{cor1}\orcid{0000-0002-5902-1522}}
\ead{andrew.winters@liu.se}
\cortext[cor1]{Corresponding author}

\address[liu]{Department of Mathematics, Division of Applied Mathematics, Link\"{o}ping University, 581 83 Link\"{o}ping, Sweden}

\begin{abstract}
We construct numerical boundary flux functions for the two-dimensional shallow water equations with a variable bottom topography that provably bound the boundary contribution to the total energy, which is the mathematical entropy, by external data in every flow regime.
In the spirit of Roe, the fluxes are built from characteristic variables and the signs of the flux Jacobian eigenvalues.
Here, however, the characteristic variables are nonlinear and derived from an energy analysis of the full nonlinear equations.
This analysis yields a one-parameter family of boundary matrices, and the free parameter is fixed by requiring congruence to the diagonal matrix of eigenvalues.
The bottom topography then enters the characteristic variables through the total water height and a solution dependent scaling.
We derive explicit fluxes for subcritical and supercritical inflow and outflow that are consistent, reduce to known versions in the absence of a bottom topography, and can be used in any discretization that weakly imposes boundary conditions through a numerical flux.
In numerical experiments with a high-order discontinuous Galerkin spectral element method, the fluxes remain stable on curved boundaries and in long-time simulations for which standard boundary treatments can crash, as well as when a moving shoreline crosses an open boundary.
We also show that the bound restricts the reference level of the bottom topography, e.g., when heights are measured from the mean sea level, and give a simple remedy.
\end{abstract}


\end{frontmatter}

\section{Introduction}

Entropy stable discretizations of nonlinear hyperbolic problems are well developed in the interior and on periodic domains, see e.g.~\cite{tadmor2003entropy}.
On a bounded domain, however, stability depends on how the boundary conditions are imposed.
Entropy stable treatments are available for solid walls~\cite{parsani2015entropy,hindenlangWall,dalcin2019conservative}.
Open boundaries are more delicate, because energy can enter (or leave) the domain with the flow.
Stability then means that the energy of the solution is bounded in terms of the external data.

A natural way to treat an open boundary is to decompose the flow into characteristic waves and prescribe data only for those that enter the domain.
This idea is closely related to the approximate Riemann solver of Roe~\cite{roe1981approximate}, which uses the eigendecomposition of a linearized flux Jacobian to upwind each wave according to its direction of propagation.
In practice, the external data is passed as an exterior solution state together with the internal solution to such a Riemann solver or another numerical flux function, e.g., the local Lax-Friedrichs flux.
This \textit{might} work and can produce meaningful results.
Whether it does, however, depends on the flow, the geometry, and the dissipation in the interior scheme, and is only known after the simulation has finished.
For nonlinear problems, a decomposition that uses linearized waves does not bound the energy of the solution in terms of the data.

Such a bound can be obtained if the characteristic viewpoint is kept, but the characteristic variables are derived from a nonlinear energy analysis instead.
The strategy has three key ingredients:
\begin{enumerate}[(i)]
   \item a nonlinear energy method that rewrites the energy flux in the normal direction as a quadratic form with a boundary matrix~\cite{nordstrom2022linear,nordstrom2022nonlinear},
   \item a congruence transformation of this boundary matrix~\cite{winters2026numerical}, and%
   \item nonlinear simultaneous approximation terms (SATs)~\cite{nordstrom2022nonlinear,nordstrom2023nonlinear,nordstrom2025open} that weakly enforce the boundary conditions by penalizing the incoming characteristic variables against appropriately scaled boundary data.
\end{enumerate}
The SATs can be translated into a numerical flux function at the boundary~\cite{winters2026numerical} so that they can be used in any discretization that weakly imposes boundary conditions via a numerical flux, e.g., finite volume or discontinuous Galerkin (DG) methods.

We consider the shallow water equations (SWE), which model geophysical flows in, e.g., lakes, rivers, estuaries, and coastal oceans.
The domain for such flows is typically only a small portion of the Earth's surface, like a stretch of a river or a coastal region that ends in the open sea.
So, artificial open boundaries are unavoidable and only limited external data is available there.
The boundary treatment must cope with flow regimes that may change between subcritical and supercritical and with a bottom topography that varies along the boundary.
Moreover, where an open boundary meets the coast, the shoreline may move during the simulation, so that parts of the boundary become wet or dry.

To apply the strategy above to the SWE we note that the energy to be bounded is the total energy of the flow, i.e., the sum of the kinetic and potential energy, which is also a mathematical entropy for the SWE~\cite{fjordholm2011well}.
Hence, we use the terms energy bound and entropy bound \textit{interchangeably}.
In the absence of a bottom topography, i.e., $b \equiv 0$, nonlinearly stable boundary flux functions were derived and tested in~\cite{winters2026numerical}.

The present work extends this nonlinear boundary flux strategy to include a bottom topography contribution in the SWE.
This nonconservative term changes the total energy, as it contains an additional potential energy contribution.
In turn, the entropy variables and the entropy fluxes change, and it is not clear a priori that the congruence transformation approach from~\cite{winters2026numerical} survives.
We show that it does, and the analysis also reveals:%
\begin{itemize}
    \item The nonlinear energy method is most naturally carried out in terms of the total water height $H = h + b$ together with the velocities. Two correction matrices are required to write all bottom contributions as complete derivatives that can be moved onto the boundary.
    \item The resulting boundary matrix is defined up to a one-parameter family of skew-symmetric splittings.
    \item Demanding congruence to the diagonal matrix of flux Jacobian eigenvalues determines the free parameter. However, the scaling of the nonlinear characteristic variables, $\alpha$, is no longer a constant as in~\cite{winters2026numerical}. Instead it depends on the water height and bottom topography, as discussed in Section~\ref{sec:energy}.
    \item The entropy, and with it the boundary fluxes, depends on the reference level from which the bottom is measured. This matters when $b$ takes negative values, as is common in coastal models that measure heights from the mean sea level, because the square root in $\alpha$ can then become imaginary. We identify which reference levels are admissible and show that it is sufficient to change the reference level inside the boundary fluxes, while the rest of the discretization remains untouched.
\end{itemize}
With the congruence transformation in hand, we derive and present an explicit form of novel boundary flux functions for all shallow water flow regimes.
The boundary fluxes also remain well-defined as the water height approaches zero, so that they can also be used when a moving shoreline crosses an open boundary.

The remainder of the paper is organized as follows.
Section~\ref{sec:DGSEM} briefly reviews the entropy analysis of the split form discontinuous Galerkin spectral element method (DGSEM) for the shallow water equations with bottom topography and identifies the boundary contribution that must be controlled.
Section~\ref{sec:generic} recalls the nonlinearly stable SATs and their relation to a numerical boundary flux.
The core of the paper is Section~\ref{sec:energy}, where we perform the nonlinear energy analysis with bottom topography, derive the boundary matrix, and find the congruence transformation.
The novel boundary flux functions are presented in Section~\ref{sec:swe-fluxes}.
Numerical results are given in Section~\ref{sec:numerical}.
Concluding remarks are drawn in the last section.
Details of the energy analysis and the derivations of the boundary fluxes are collected in the appendices.

\section{Entropy analysis of the split form DGSEM with bottom topography}\label{sec:DGSEM}

We consider the two-dimensional shallow water equations with a non-constant, time independent bottom topography $b = b(x,y)$
\begin{equation}
    \label{eq:swe_balance}
    \statevec{q}_t + \spacevec\nabla\cdot\bigstatevec{f} + \statevec{s}(\statevec{q},\spacevec\nabla b) = 0,
\end{equation}
where
\begin{equation}
   \label{eq:swe_cons}
    \statevec{q}
    =
   \begin{pmatrix}
   h\\[0.05cm]
   h v_1\\[0.05cm]
   h v_2\\[0.05cm]
   \end{pmatrix},
   \quad
   \statevec{f}_1
   =
   \begin{pmatrix}
   h v_1\\[0.05cm]
   h v_1^2 + \frac{g}{2}h^2\\[0.05cm]
   h v_1 v_2\\[0.05cm]
   \end{pmatrix},
   \quad
   \statevec{f}_2
   =
   \begin{pmatrix}
   h v_2\\[0.05cm]
   h v_1 v_2\\[0.05cm]
   h v_2^2 + \frac{g}{2}h^2\\[0.05cm]
   \end{pmatrix},
   \quad\text{and}\quad
   \statevec{s}
   =
   \begin{pmatrix}
   0\\[0.05cm]
   g h b_x\\[0.05cm]
   g h b_y\\[0.05cm]
   \end{pmatrix}.
\end{equation}
Here, $h$ is the water height, $v_1, v_2$ are the velocities in the $x$ and $y$ directions, and $g$ is the gravitational constant.
The physical flux in an arbitrary normal direction $\spacevec{n} = (n_1, n_2)^T$ is
\begin{equation}
   \label{eq:normal_flux}
   \statevec{f}_n = n_1 \statevec{f}_1 + n_2 \statevec{f}_2
   =
   \begin{pmatrix}
   h v_n\\[0.05cm]
   h v_1 v_n  + \frac{g}{2}h^2 n_1\\[0.05cm]
   h v_2 v_n + \frac{g}{2}h^2 n_2\\[0.05cm]
   \end{pmatrix}\quad\textrm{with}\quad v_n = n_1 v_1 + n_2 v_2.
\end{equation}

The total energy plays the role of the mathematical entropy~\cite{tadmor2003entropy,fjordholm2011well,wintermeyer2017entropy}
\begin{equation}
   \label{eq:ent_func}
   S(\statevec{q}) = \frac{h}{2}(v_1^2 + v_2^2) + \frac{g}{2}h^2 + g h b,
\end{equation}
with the associated entropy flux in the normal direction
\begin{equation}
   \label{eq:ent_flux_n}
   F^{\ent}_n = h v_n\left(\frac{1}{2}(v_1^2 + v_2^2) + g(h+b)\right) = h v_n\left(\frac{1}{2}(v_1^2 + v_2^2) + gH\right),
\end{equation}
where we introduce the total water height $H = h + b$.
The entropy variables are
\begin{equation}
   \label{eq:ent_vars}
   \Vvec = \frac{\partial S}{\partial \statevec{q}}
   =
   \begin{pmatrix}
   g (h + b) - \frac{1}{2}(v_1^2 + v_2^2)\\[0.05cm]
   v_1\\[0.05cm]
   v_2\\[0.05cm]
   \end{pmatrix}
   =
   \begin{pmatrix}
   g H - \frac{1}{2}(v_1^2 + v_2^2)\\[0.05cm]
   v_1\\[0.05cm]
   v_2\\[0.05cm]
   \end{pmatrix}.
\end{equation}
Contracting \eqref{eq:swe_balance} with $\Vvec$ and assuming $b_t = 0$ gives the entropy conservation law $S_t + \spacevec\nabla\cdot\spacevec{F}^{\ent} = 0$ for smooth solutions, where the nonconservative term is absorbed into the entropy flux~\cite{fjordholm2011well}.

We discretize \eqref{eq:swe_balance} with the split form nodal DGSEM on curvilinear quadrilateral meshes.
As our focus is the boundary treatment, we only summarize the relevant parts and refer to~\cite{gassner2016split,winters2021} for a detailed description of the split form DGSEM and to~\cite{wintermeyer2017entropy,ersing2024entropy,renac2019entropy} for the discretization of the nonconservative term.
The nodal DGSEM is built from the weak form of the equations where Lagrange interpolating polynomials of degree $N$ are the test functions.
Integrals are approximated by Legendre-Gauss-Lobatto (LGL) quadrature, where the quadrature nodes are collocated with the interpolation nodes.
The resulting discrete derivative and integration matrices satisfy the summation-by-parts (SBP) property for any polynomial order~\cite{gassner2013skew}.
Together with an entropy conservative split form of the volume terms, the SBP property moves all volume contributions to the entropy onto the element surfaces~\cite{wintermeyer2017entropy}.
There, neighboring elements are coupled, and boundary conditions are weakly enforced, through a numerical flux function in the normal direction, $\statevec{F}^*_n$, and a surface contribution of the nonconservative term, $\statevec{D}^{\diamond}_n$.

For the entropy conservative and well-balanced discretization of Wintermeyer et al.~\cite{wintermeyer2017entropy} the nonconservative surface contribution is
\begin{equation}
    \label{eq:noncons_surface}
    \statevec{D}^{\diamond}_n
    =
    \begin{pmatrix}
        0\\[0.05cm]
        \frac{g}{2} h \jump{b} n_1\\[0.05cm]
        \frac{g}{2} h \jump{b} n_2
    \end{pmatrix},
\end{equation}
which is proportional to the jump in the bottom topography, $\jump{b}$, i.e., the external value minus the internal one.
Throughout this work we assume that the bottom topography is continuous across the physical boundary.
This is a natural assumption, as the bottom is a fixed and known function and not a solution variable.
Thus, $\jump{b} = 0$ and $\statevec{D}^{\diamond}_n$ vanishes at physical boundaries.

Summing over all elements, the contributions from the interior interfaces cancel, and only the physical boundary remains.
The total discrete entropy, $\energy = \int_{\Omega,N} S\,\mathrm{d}\Omega$, then satisfies
\begin{equation}
   \label{eq:bndyContrib}
   \frac{d\energy}{dt} + \int\limits_{\partial\Omega,N} \left\{F_n^{\ent} + \Vvec^T\left(\statevec{F}^*_n - \statevec{F}_n\right)\right\}\hat{s}\dS = 0,
\end{equation}
where $\statevec{F}_n$ is the physical flux \eqref{eq:normal_flux} evaluated from the interior solution, $\hat{s}$ is the surface element, and the subscript $N$ denotes LGL quadrature.
If entropy dissipation is added at the interior interfaces, the equality in \eqref{eq:bndyContrib} becomes an inequality as energy is dissipated.
Hence, the boundedness of the approximation depends only on the choice of $\statevec{F}^*_n$ at the physical boundary.

The statement \eqref{eq:bndyContrib} has the same structure as the case where $b\equiv 0$ analyzed in~\cite{winters2026numerical}.
However, the entropy variables $\Vvec$ and the entropy flux $F_n^{\ent}$ now \textit{depend} on the bottom topography, which varies in space but is not a solution variable.
This requires careful consideration in the analysis below.
Our goal is to design $\statevec{F}^*_n$ at open boundaries such that the boundary contribution in \eqref{eq:bndyContrib} is bounded by external data.

\subsection{Nonlinearly stable boundary conditions and boundary flux functions}\label{sec:generic}

We briefly recall the nonlinearly stable SATs from~\cite{nordstrom2022nonlinear,nordstrom2023nonlinear} and how they translate into a numerical boundary flux~\cite{winters2026numerical}.
The nonlinear energy method rewrites the boundary integral of the entropy flux as a quadratic form
\begin{equation}
   \label{eq:bndyMatrixA}
   \int\limits_{\partial \Omega} F_n^{\ent}\dS =
   \int\limits_{\partial \Omega} \Uvec^T\AMat\,\Uvec \dS,
\end{equation}
for a suitable set of variables $\Uvec$ and a symmetric boundary matrix $\AMat$.
Suppose we have a congruence transformation $\AMat = \TMat\,\LambMat\,\TMat^T$ with a nonsingular matrix $\TMat$ and a diagonal matrix $\LambMat$.
In contrast to an eigendecomposition, $\TMat$ need not be orthogonal, but the number of positive and negative entries in $\LambMat$ is the same as the number of positive and negative eigenvalues of $\AMat$.
Defining the nonlinear characteristic variables $\Wvec = \TMat^T\Uvec$ gives
\begin{equation}
   \label{eq:entFluxAlt}
   \Uvec^T\AMat\,\Uvec = \Wvec^T\LambMat\,\Wvec = (\Wplus)^T\LambPlus\Wplus - (\Wminus)^T\absLambM\Wminus,
\end{equation}
where $\Wplus = \IPlus\Wvec$ and $\Wminus = \IMinus\Wvec$ collect the variables that correspond to positive and negative entries of $\LambMat$, respectively.
Information at the boundary is controlled by the SAT, a penalty term that acts only on the incoming characteristic variables $\Wminus$ and weakly drives them towards the boundary data,
\begin{equation}
   \label{eq:sat_term}
   \textrm{SAT} \equiv 2\,\TMat\,\IMinus\,\sqrtLambM\left(\sqrtLambM\Wminus - \Gvec\right).
\end{equation}
Above, $\Gvec$ is the vector of boundary data that matches the scaling of $\sqrtLambM\Wminus$.
Contracting \eqref{eq:sat_term} with $\Uvec$ and completing the square gives~\cite{nordstrom2023nonlinear,winters2026numerical}
\begin{equation}
   \label{eq:generic_bound}
   \Wvec^T\LambMat\,\Wvec + \Uvec^T\textrm{SAT}
   = -\Gvec^T\Gvec + (\Wplus)^T\LambPlus\Wplus + \left(\sqrtLambM\Wminus - \Gvec\right)^{\!T}\!\left(\sqrtLambM\Wminus - \Gvec\right),
\end{equation}
so that
\begin{equation}
   \label{eq:generic_bound3}
    \frac{d \energy}{dt} = \int\limits_{\partial\Omega} \Gvec^T\Gvec - (\Wplus)^T\LambPlus\Wplus - \left(\sqrtLambM\Wminus - \Gvec\right)^{\!T}\!\left(\sqrtLambM\Wminus - \Gvec\right)\dS \leq \int\limits_{\partial\Omega} \Gvec^T\Gvec\dS,
\end{equation}
and the entropy is bounded by the external data.

The split form DGSEM recovers the bound \eqref{eq:generic_bound3} if the numerical flux penalty in \eqref{eq:bndyContrib} contracts to the SAT contribution~\cite{winters2026numerical}
\begin{equation}
   \label{eq:generic_relation}
      \Vvec^T\left(\statevec{F}^*_n - \statevec{F}_n\right) = \Uvec^T\textrm{SAT} = 2\,\Uvec^T\TMat\,\IMinus\,\sqrtLambM\left(\sqrtLambM\Wminus - \Gvec\right).
\end{equation}
For the shallow water equations with bottom topography the remaining tasks are to identify the boundary matrix $\AMat$ and variables $\Uvec$ from a nonlinear energy analysis, find the congruence transformation $\TMat$, and resolve the mismatch between the entropy variables $\Vvec$ and the variables $\Uvec$ in \eqref{eq:generic_relation}.

\section{Nonlinear energy analysis with bottom topography}\label{sec:energy}

Herein, we derive the boundary matrix $\AMat$, identify the variables $\Uvec$, and determine the congruence transformation $\TMat$ for the shallow water equations with bottom topography.
We follow the strategy of~\cite{nordstrom2022linear} and derive an energy estimate directly from a primitive variable form of the equations.
The new aspects compared to the $b\equiv 0$ case are the choice of variables and the solution dependent scaling in the congruence transformation.

\subsection{A primitive variable formulation in terms of the total water height}

Expanding the derivatives in \eqref{eq:swe_balance}, subtracting $v_1$ (respectively $v_2$) times the continuity equation from the momentum equations, and assuming $h > 0$ yields the primitive form of the SWE
\begin{equation}
    \label{eq:swe_prim}
    \begin{aligned}
        h_t + v_1 h_x + h (v_1)_x + v_2 h_y + h (v_2)_y &= 0,\\
        (v_1)_t + v_1 (v_1)_x + v_2 (v_1)_y + g (h + b)_x &= 0,\\
        (v_2)_t + v_1 (v_2)_x + v_2 (v_2)_y + g (h + b)_y &= 0.
    \end{aligned}
\end{equation}
The bottom only enters the momentum equations through the gradient of the total water height.
This motivates the use of $H = h + b$ as the variable in place of the water height.
As the bottom is time independent, $H_t = h_t$, and $h_x = H_x - b_x$, $h_y = H_y - b_y$, \eqref{eq:swe_prim} becomes
\begin{equation}
    \label{eq:swe_prim_H}
    \begin{aligned}
        H_t + v_1 H_x + (H - b)(v_1)_x + v_2 H_y + (H - b)(v_2)_y - v_1 b_x - v_2 b_y &= 0,\\
        (v_1)_t + v_1 (v_1)_x + v_2 (v_1)_y + g H_x &= 0,\\
        (v_2)_t + v_1 (v_2)_x + v_2 (v_2)_y + g H_y &= 0.
    \end{aligned}
\end{equation}
We write \eqref{eq:swe_prim_H} in quasi-linear form for the primitive variables $\zvec = (H, v_1, v_2)^T$
\begin{equation}
    \label{eq:quasi_linear}
    \zvec_t + \AxMat\,\zvec_x + \AyMat\,\zvec_y + \CMat\,\zvec = 0,
\end{equation}
with
\begin{equation}
    \label{eq:quasi_linear_mats}
    \AxMat =
    \begin{pmatrix}
        v_1 & H - b & 0\\[0.05cm]
        g & v_1 & 0\\[0.05cm]
        0 & 0 & v_1
    \end{pmatrix},
    \quad
    \AyMat =
    \begin{pmatrix}
        v_2 & 0 & H - b\\[0.05cm]
        0 & v_2 & 0\\[0.05cm]
        g & 0 & v_2
    \end{pmatrix},
    \quad
    \CMat =
    \begin{pmatrix}
        0 & -b_x & -b_y\\[0.05cm]
        0 & 0 & 0\\[0.05cm]
        0 & 0 & 0
    \end{pmatrix}.
\end{equation}

\subsection{Symmetrization and the total energy}

We seek a diagonal positive definite matrix $\PMat$ such that $\PMat\,\AxMat$ and $\PMat\,\AyMat$ are symmetric.
For $\PMat = p_1\,\text{diag}(1, p_2, p_3)$ symmetry requires $g p_2 = H - b$ and $g p_3 = H - b$.
The remaining factor $p_1 > 0$ is selected so that the norm induced by $\PMat$ recovers the total energy.
Taking $p_1 = g/2$ we arrive at
\begin{equation}
    \label{eq:symmetrizer}
    \PMat = \frac{1}{2}\text{diag}\left(g,\, H - b,\, H - b\right) = \frac{1}{2}\text{diag}\left(g,\, h,\, h\right),
\end{equation}
together with the symmetric matrices
\begin{equation}
    \label{eq:PA}
    \PMat\,\AxMat
    =
    \frac{1}{2}
    \begin{pmatrix}
        g v_1 & g h & 0\\[0.05cm]
        g h & h v_1 & 0\\[0.05cm]
        0 & 0 & h v_1
    \end{pmatrix},
    \quad
    \PMat\,\AyMat
    =
    \frac{1}{2}
    \begin{pmatrix}
        g v_2 & 0 & g h\\[0.05cm]
        0 & h v_2 & 0\\[0.05cm]
        g h & 0 & h v_2
    \end{pmatrix}.
\end{equation}
The weighted norm of the primitive variables is
\begin{equation}
    \label{eq:norm_energy}
    \zvec^T\PMat\zvec = \frac{g}{2}(h + b)^2 + \frac{h}{2}(v_1^2 + v_2^2)
    = \frac{h}{2}(v_1^2 + v_2^2) + \frac{g}{2}h^2 + g h b + \frac{g}{2}b^2
    = S + \frac{g}{2}b^2.
\end{equation}
So, the norm differs from the entropy \eqref{eq:ent_func} by the term $g b^2/2$, which is independent of time.
Thus, $(\zvec^T\PMat\zvec)_t = S_t$, i.e., the time rate of change in the total energy.

Multiplying \eqref{eq:quasi_linear} from the left by $2\zvec^T\PMat$ and using the symmetry of $\PMat$, $\PMat\,\AxMat$, and $\PMat\,\AyMat$ we find
\begin{equation}
    \label{eq:energy_raw}
    (\zvec^T\PMat\zvec)_t + (\zvec^T\PMat\,\AxMat\zvec)_x + (\zvec^T\PMat\,\AyMat\zvec)_y
    + \zvec^T\left(2\PMat\,\CMat - \PMat_t - (\PMat\,\AxMat)_x - (\PMat\,\AyMat)_y\right)\zvec = 0.
\end{equation}
In contrast to the linear analysis, the last term in \eqref{eq:energy_raw} does not vanish.
Applying the continuity equation (see~\ref{app:extra_term} for the details) we find that the last term in \eqref{eq:energy_raw} can be written as a complete derivative
\begin{equation}
    \label{eq:extra_term}
    \zvec^T\left(2\PMat\,\CMat - \PMat_t - (\PMat\,\AxMat)_x - (\PMat\,\AyMat)_y\right)\zvec
    = -\frac{g}{2}\left(H^2 v_1\right)_x - \frac{g}{2}\left(H^2 v_2\right)_y.
\end{equation}
Moreover, the fluxes in \eqref{eq:energy_raw} satisfy
\begin{equation}
    \label{eq:flux_quadratic}
    \zvec^T\PMat\,\AxMat\zvec = F^{\ent}_1 + \frac{g}{2} H^2 v_1,
    \qquad
    \zvec^T\PMat\,\AyMat\zvec = F^{\ent}_2 + \frac{g}{2} H^2 v_2,
\end{equation}
with $F^{\ent}_1 = h v_1(\frac{1}{2}|\spacevec{v}|^2 + gH)$ and $F^{\ent}_2 = h v_2(\frac{1}{2}|\spacevec{v}|^2 + gH)$.
Inserting \eqref{eq:extra_term} and \eqref{eq:flux_quadratic} into \eqref{eq:energy_raw} recovers the entropy conservation law $S_t + (F^{\ent}_1)_x + (F^{\ent}_2)_y = 0$, as expected.

\subsection{Moving the bottom contributions onto the boundary}

To obtain a boundary matrix we write the complete derivatives in \eqref{eq:extra_term} as quadratic forms.
That is, we seek correction matrices $\KxMat$ and $\KyMat$ such that
\begin{equation}
    \label{eq:K_condition}
    \zvec^T\PMat\,\KxMat\zvec = \frac{g}{2}H^2 v_1
    \quad\text{and}\quad
    \zvec^T\PMat\,\KyMat\zvec = \frac{g}{2}H^2 v_2,
\end{equation}
where $\PMat\,\KxMat$ and $\PMat\,\KyMat$ are symmetric.
As shown in~\ref{app:correction}, a simple choice is
\begin{equation}
    \label{eq:K_mats}
    \KxMat =
    \begin{pmatrix}
        0 & \frac{H}{2} & 0\\[0.05cm]
        \frac{g H}{2 h} & 0 & 0\\[0.05cm]
        0 & 0 & 0
    \end{pmatrix},
    \qquad
    \KyMat =
    \begin{pmatrix}
        0 & 0 & \frac{H}{2}\\[0.05cm]
        0 & 0 & 0\\[0.05cm]
        \frac{g H}{2 h} & 0 & 0
    \end{pmatrix}.
\end{equation}
With these, the energy equation \eqref{eq:energy_raw} becomes
\begin{equation}
    \label{eq:energy_cons}
    (\zvec^T\PMat\zvec)_t + \left(\zvec^T\PMat(\AxMat - \KxMat)\zvec\right)_x + \left(\zvec^T\PMat(\AyMat - \KyMat)\zvec\right)_y = 0.
\end{equation}
Integrating over the domain $\Omega$ and applying the divergence theorem yields
\begin{equation}
    \label{eq:energy_integral}
    \frac{d}{dt}\int\limits_{\Omega}\zvec^T\PMat\zvec\,\textrm{d}\Omega
    +
    \int\limits_{\partial\Omega}\zvec^T\left[\PMat(\AxMat - \KxMat)n_1 + \PMat(\AyMat - \KyMat)n_2\right]\zvec\dS
    = 0.
\end{equation}

The boundary term in \eqref{eq:energy_integral} is simplified by a rotation into the normal direction and a rescaling.
We introduce the rotation matrix and the square root of the symmetrizer \eqref{eq:symmetrizer}
\begin{equation}
    \label{eq:rotation}
    \NMat =
    \begin{pmatrix}
        1 & 0 & 0\\[0.05cm]
        0 & n_1 & n_2\\[0.05cm]
        0 & -n_2 & n_1
    \end{pmatrix},
    \qquad
    \SMat
    =
    \frac{1}{\sqrt{2}}\,\text{diag}\left(\sqrt{g},\,\sqrt{h},\,\sqrt{h}\right)
    =
    \frac{1}{\sqrt{2g}}\,\text{diag}\left(g,\,c,\,c\right),
\end{equation}
where $\SMat^2 = \PMat$ and $c = \sqrt{gh}$.
With these we define the scaled and rotated primitive variables
\begin{equation}
    \label{eq:rotatedPrimVars}
    \Uvec
    =
    \SMat\,\NMat\,\zvec
    =
    \frac{1}{\sqrt{2g}}
    \begin{pmatrix}
        g H\\[0.05cm]
        c v_n\\[0.05cm]
        c v_\tau
    \end{pmatrix},
\end{equation}
where $v_\tau = -n_2 v_1 + n_1 v_2$ is the tangential velocity.
In these variables the boundary term becomes
\begin{equation}
    \label{eq:bndy_quadratic}
    \zvec^T\left[\PMat(\AxMat - \KxMat)n_1 + \PMat(\AyMat - \KyMat)n_2\right]\zvec
    =
    \Uvec^T\BMat\,\Uvec,
\end{equation}
where the boundary matrix, derived in~\ref{app:bndy_matrix}, is
\begin{equation}
    \label{eq:B_mat}
    \BMat
    =
    \begin{pmatrix}
        v_n & \frac{c}{2}\left(1 - \frac{b}{h}\right) & 0\\[0.05cm]
        \frac{c}{2}\left(1 - \frac{b}{h}\right) & v_n & 0\\[0.05cm]
        0 & 0 & v_n
    \end{pmatrix}
    =
    \begin{pmatrix}
        v_n & c & 0\\[0.05cm]
        c & v_n & 0\\[0.05cm]
        0 & 0 & v_n
    \end{pmatrix}
    -
    \begin{pmatrix}
        0 & \frac{c}{2} & 0\\[0.05cm]
        \frac{c}{2} & 0 & 0\\[0.05cm]
        0 & 0 & 0
    \end{pmatrix}
    -
    \begin{pmatrix}
        0 & \frac{c b}{2 h} & 0\\[0.05cm]
        \frac{c b}{2 h} & 0 & 0\\[0.05cm]
        0 & 0 & 0
    \end{pmatrix}.
\end{equation}
The first matrix on the right of \eqref{eq:B_mat} is the symmetrized boundary matrix of the linear analysis, the second matrix is the nonlinear correction already present in the $b\equiv 0$ case~\cite{nordstrom2022linear}, and the third matrix comes from the bottom topography terms.

The energy estimate \eqref{eq:energy_integral} becomes
\begin{equation}
    \label{eq:energy_bndy}
    \frac{d}{dt}\int\limits_{\Omega}\zvec^T\PMat\zvec\,\textrm{d}\Omega
    +
    \int\limits_{\partial\Omega}\Uvec^T\BMat\,\Uvec\dS
    = 0,
\end{equation}
and a direct computation confirms
\begin{equation}
    \label{eq:B_contraction}
    \Uvec^T\BMat\,\Uvec
    =
    \frac{1}{2g}\left(c^2 v_n (v_n^2 + v_\tau^2) + 2 g^2 h H v_n\right)
    =
    \frac{h v_n}{2}\left(v_1^2 + v_2^2\right) + g h H v_n
    =
    F^{\ent}_n,
\end{equation}
where we used $v_n^2 + v_\tau^2 = v_1^2 + v_2^2$.
Thus, the quadratic form recovers the entropy flux in the normal direction \eqref{eq:ent_flux_n}, including all bottom contributions.

\subsection{A family of boundary matrices}

The boundary matrix \eqref{eq:B_mat} is not unique.
Combining the last two matrices in \eqref{eq:B_mat} and using $c^2 + g b = g H$ we have
\begin{equation}
    \frac{c}{2} + \frac{c b}{2 h} = \frac{c^2 + g b}{2 c} = \frac{g H}{2 c}.
\end{equation}
Define the matrices
\begin{equation}
    \label{eq:split_mats}
    \BLin
    =
    \begin{pmatrix}
        v_n & c & 0\\[0.05cm]
        c & v_n & 0\\[0.05cm]
        0 & 0 & v_n
    \end{pmatrix},
    \qquad
    \DOne
    =
    \begin{pmatrix}
        v_n & 0 & 0\\[0.05cm]
        0 & 0 & 0\\[0.05cm]
        0 & 0 & 0
    \end{pmatrix},
    \qquad
    \DTwo
    =
    \begin{pmatrix}
        0 & \frac{gH}{2c} & 0\\[0.05cm]
        \frac{gH}{2c} & 0 & 0\\[0.05cm]
        0 & 0 & 0
    \end{pmatrix},
\end{equation}
such that $\BMat = \BLin - \DTwo$.
The matrices $\DOne$ and $\DTwo$ are two matrix representations of the same scalar quantity
\begin{equation}
    \Uvec^T\DOne\,\Uvec = \Uvec^T\DTwo\,\Uvec = \frac{g}{2}H^2 v_n.
\end{equation}
Therefore, adding zero in the form $\beta(\DOne - \DTwo)$ with $\beta\in\mathbb{R}$ gives a one-parameter family of boundary matrices
\begin{equation}
    \label{eq:B_family}
    \BMat_\beta = \BLin - \DTwo + \beta\left(\DOne - \DTwo\right)
    =
    \begin{pmatrix}
        (1 + \beta)v_n & c - (1+\beta)\frac{gH}{2c} & 0\\[0.1cm]
        c - (1+\beta)\frac{gH}{2c} & v_n & 0\\[0.1cm]
        0 & 0 & v_n
    \end{pmatrix},
\end{equation}
for which $\Uvec^T\BMat_\beta\Uvec = F^{\ent}_n$ for all $\beta$.
The family \eqref{eq:B_family} corresponds to different skew-symmetric splittings of the bottom and pressure contributions.
As in the $b\equiv 0$ case~\cite{winters2026numerical}, the energy analysis alone gives no guidance on how to choose $\beta$.

\subsection{Congruence transformation and the solution dependent scaling}\label{sec:congruence}

To remove the ambiguity we require, as in~\cite{winters2026numerical}, that the boundary matrix is congruent to the diagonal matrix of eigenvalues of the shallow water flux Jacobian in the normal direction
\begin{equation}
    \label{eq:switch-matrix}
    \LambMat = \text{diag}(v_n - c , v_n, v_n + c).
\end{equation}
By Sylvester's law of inertia~\cite{horn2012}, congruent matrices share the number of positive, negative, and zero eigenvalues.
Thus, a congruence $\BMat_\beta = \TMat\,\LambMat\,\TMat^T$ guarantees that the number of boundary conditions required to bound the energy switches with the normal Froude number
as predicted by the linear analysis~\cite{nordstrom2022linear,nordstrom2020}.
Notably, the eigenvalues in \eqref{eq:switch-matrix} do not depend on the bottom topography.

The bottom topography does not alter the structure of the boundary matrix and we take the ansatz for the congruence transformation from~\cite{winters2026numerical}
\begin{equation}
    \label{eq:TMat}
    \TMat
    =
    \begin{pmatrix}
        \frac{\alpha}{\sqrt{2}} & 0 & \frac{\alpha}{\sqrt{2}}\\[0.1cm]
        -\frac{1}{\sqrt{2}} & 0 & \frac{1}{\sqrt{2}}\\[0.1cm]
        0 & 1 & 0
    \end{pmatrix},
\end{equation}
with a scaling $\alpha$ to be determined.
A direct computation gives
\begin{equation}
    \label{eq:TLT}
    \TMat\,\LambMat\,\TMat^T
    =
    \begin{pmatrix}
        \alpha^2 v_n & \alpha c & 0\\[0.1cm]
        \alpha c & v_n & 0\\[0.1cm]
        0 & 0 & v_n
    \end{pmatrix}.
\end{equation}
Comparing \eqref{eq:TLT} with \eqref{eq:B_family} entry by entry, the congruence holds if and only if
\begin{equation}
    \label{eq:matching}
    \alpha^2 = 1 + \beta
    \quad\text{and}\quad
    \alpha c = c - (1+\beta)\frac{gH}{2c}.
\end{equation}
Eliminating $\beta$ leads to a quadratic equation for the scaling
\begin{equation}
    \label{eq:alpha_quadratic}
    \alpha^2 + \frac{2c^2}{gH}\alpha - \frac{2c^2}{gH} = 0.
\end{equation}
Its discriminant $4c^2(c^2 + 2gH)/(g^2H^2)$ is positive for any wet state with $H > 0$ (see Section~\ref{sec:datum} for $H \leq 0$), and the two real roots are
\begin{equation}
    \label{eq:alphas}
    \alpha = \frac{c^2}{gH}\left(-1 \pm \sqrt{1 + \frac{2gH}{c^2}}\right)
    = \frac{h}{h + b}\left(-1 \pm \sqrt{3 + \frac{2b}{h}}\right).
\end{equation}
In the absence of a bottom topography, $b\equiv 0$, \eqref{eq:alphas} gives $\alpha = -1\pm\sqrt{3}$, which is exactly the scaling found in~\cite{winters2026numerical}.
As in~\cite{winters2026numerical}, we select the positive root.
The form \eqref{eq:alphas} follows directly from the derivation.
Rationalizing its positive root gives the equivalent expression
\begin{equation}
    \label{eq:alpha_rational}
    \alpha = \frac{2}{1 + \sqrt{1 + 2H/h}} = \frac{2}{1 + \sqrt{3 + 2b/h}},
\end{equation}
which avoids the division by the total water height $H$ and is more numerically stable in practice.
From now on, $\alpha$ always denotes the form \eqref{eq:alpha_rational}.
With $\alpha$ fixed, the splitting parameter in \eqref{eq:B_family} is determined from $\beta = \alpha^2 - 1$.
This gives the boundary matrix $\AMat = \BMat_{\alpha^2-1} = \TMat\,\LambMat\,\TMat^T$.
The bottom topography is hidden entirely in the solution dependent scaling $\alpha$ and in the variables $\Uvec$.

\begin{remark}\label{rem:alpha_identity}
The quadratic \eqref{eq:alpha_quadratic} provides the identity
\begin{equation}
    \label{eq:alpha_identity}
    \frac{\alpha^2}{2}H = h\left(1 - \alpha\right)
    \quad\Longleftrightarrow\quad
    \alpha^2 g H = 2c^2(1 - \alpha).
\end{equation}
This identity is used repeatedly to simplify the boundary fluxes in Section~\ref{sec:swe-fluxes}.
\end{remark}

\begin{remark}\label{rem:alpha_stable}
From \eqref{eq:alpha_rational} we see that $0 < \alpha < 1$ whenever $H > 0$ and that $\alpha$ decreases monotonically as $b/h$ increases.
For $b \geq 0$ both forms \eqref{eq:alphas} and \eqref{eq:alpha_rational} are accurate for arbitrarily small water heights $h > 0$.
The form \eqref{eq:alpha_rational} is preferable when $H$ is close to zero in a wet region, e.g., when $b$ is measured from the still water level, because \eqref{eq:alphas} then suffers from cancellation and is undefined for $H = 0$.
Moreover, for $b > 0$ the form \eqref{eq:alpha_rational} has the well-defined limit $\alpha \to 0$ as $h \to 0$.
\end{remark}

With the transformation matrix \eqref{eq:TMat} we define the nonlinear characteristic variables
\begin{equation}
    \label{eq:swe-charvars}
    \Wvec = \TMat^T \Uvec
    =
    \frac{1}{2\sqrt{g}}
    \begin{pmatrix}
    \alpha g H - c\, v_n\\[0.1cm]
    \sqrt{2}\, c\, v_\tau\\[0.1cm]
    \alpha g H + c\, v_n\\[0.1cm]
    \end{pmatrix},
\end{equation}
so that $F^{\ent}_n = \Wvec^T\LambMat\,\Wvec$.

\subsection{The reference level of the bottom topography}\label{sec:datum}

\begin{figure}[!ht]
   \centering
   \includegraphics[width=\textwidth]{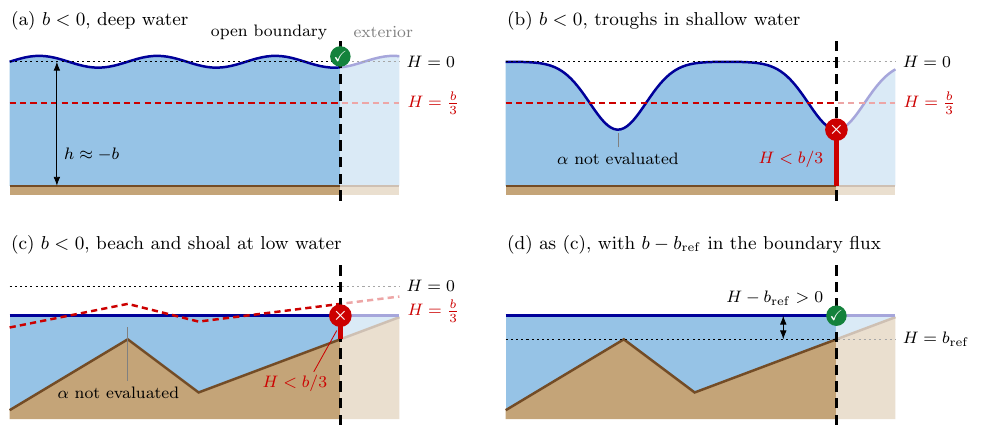}
   \caption{Influence of the reference level on the scaling $\alpha$ for $b < 0$. All levels are given in terms of the total water height, i.e., $H = 0$ is the reference level. The configurations are shown in cross sections normal to an open boundary (vertical dashed line). The scaling is real-valued if and only if $H \geq b/3$ (thick dashed line in (a)--(c)). This condition matters only at the open boundary, because $\alpha$ is not evaluated in the interior, where all configurations shown are admissible. Check marks and crosses indicate whether the condition holds at the open boundary. (a)~In deep water it holds with a large margin. (b),~(c)~In shallow water it fails if the surface at the open boundary lies below $b/3$, e.g., in the trough of a wave or on a beach at low water, whereas the same water state is harmless in the interior. (d)~Measuring the bottom from $b_{\mathrm{ref}} \leq \min_{\partial\Omega} b$ in the boundary flux removes the restriction. The bottom may lie below $b_{\mathrm{ref}}$ in the interior. The sketches are not to scale.}
   \label{fig:datum}
\end{figure}

The scaling \eqref{eq:alpha_rational} is real-valued if and only if $3 + 2b/h \geq 0$, or equivalently $H \geq b/3$.
For $b \geq 0$ this always holds, also at dry points.
For $b < 0$, which is common when heights are measured from the mean sea level, it can be violated, see Figure~\ref{fig:datum}.
In deep water, where $H \approx 0$, the condition holds with a large margin.
In shallow water, e.g., near a shoreline, the surface can drop below the level $b/3$.
Then $\alpha$ is complex, and the congruence transformation and the entropy bound are lost.

This restriction is a property of the entropy and not of the ansatz \eqref{eq:TMat}.
The governing equations \eqref{eq:swe_balance} contain only $\spacevec\nabla b$, so the level from which $b$ is measured is a free choice.
The entropy \eqref{eq:ent_func}, however, depends on it, as adding a constant $b_0$ to $b$ changes $S$ by $g b_0 h$.
For instance, consider critical outflow, $v_n = c$, with $v_\tau = 0$.
There, the entropy flux \eqref{eq:ent_flux_n} is
\begin{equation}
    F^{\ent}_n = h c\left(\frac{c^2}{2} + g H\right) = \frac{g h^2 c}{2}\left(3 + \frac{2b}{h}\right),
\end{equation}
which has the same sign as the expression under the square root in \eqref{eq:alpha_rational}.
If it is negative, entropy enters the domain.
However, for $v_n > c$ all characteristic variables are outgoing, so there is no boundary condition available to control this growth.
Hence, no choice of $\alpha$ can recover the bound.

The freedom in the reference level also provides the remedy.
Within the boundary fluxes we replace $b$ by $b - b_{\mathrm{ref}}$, also in $H$ and $\Hext$, with a constant $b_{\mathrm{ref}} \leq \min_{\partial\Omega} b$.
Then $\alpha$ is real-valued for any $h > 0$, and the bound holds for the entropy shifted by $-g b_{\mathrm{ref}} h$.
As $\alpha$ is only evaluated at open boundaries, the rest of the discretization remains unchanged.

\section{Shallow water boundary flux functions with bottom topography}\label{sec:swe-fluxes}

We now translate the SAT into numerical boundary fluxes via \eqref{eq:generic_relation}.
First, we resolve the mismatch between the entropy variables and the variables $\Uvec$.
The entropy variables \eqref{eq:ent_vars} are related to the primitive variables by
\begin{equation}
   \label{eq:ent_transform}
   \Vvec
   =
   \begin{pmatrix}
   g & -\frac{v_1}{2} & -\frac{v_2}{2}\\[0.05cm]
   0 & 1 & 0\\[0.05cm]
   0 &  0 & 1\\[0.05cm]
   \end{pmatrix}
   \begin{pmatrix}
   H\\[0.05cm]
   v_1\\[0.05cm]
   v_2\\[0.05cm]
   \end{pmatrix}
   =
   \MMat\zvec.
\end{equation}
Substituting \eqref{eq:ent_transform} and $\Uvec = \SMat\,\NMat\,\zvec$ into \eqref{eq:generic_relation} we have
\begin{equation}
   \zvec^T\MMat^T\left(\statevec{F}^*_n - \statevec{F}_n\right)
   =
   \zvec^T\NMat^T\,\SMat\left(2\,\TMat\,\IMinus\,\sqrtLambM\left(\sqrtLambM\Wminus - \Gvec\right)\right),
\end{equation}
which, as both sides are contracted with the primitive variables, holds provided
\begin{equation}
   \label{eq:swe_relation2}
   \statevec{F}^*_n - \statevec{F}_n = 2\,\invMMatT\,\NMat^T\,\SMat\,\TMat\,\IMinus\,\sqrtLambM\left(\sqrtLambM\Wminus - \Gvec\right).
\end{equation}
The relation \eqref{eq:swe_relation2} is the target for the boundary flux functions.

For the boundary data we use the same ansatz as in~\cite{winters2026numerical}
\begin{equation}
    \label{eq:G_ansatz}
    \Gvec = \sqrt{\absLambMExt}\,\WminusExt,
    \quad\text{with}\quad
    \WminusExt = \IMinus\,\TMat^T\,\Uext,
    \quad
    \Uext = \SMat_{\ext}\,\NMat\,\zext,
    \quad
    \zext = (\Hext,\, v_1^{\ext},\, v_2^{\ext})^T,
\end{equation}
where $\Hext = \hext + b$, $\SMat_{\ext} = \frac{1}{\sqrt{2g}}\text{diag}(g,\cext,\cext)$, $\cext = \sqrt{g\hext}$, and $\absLambMExt$ contains the absolute value of the eigenvalues \eqref{eq:switch-matrix} evaluated with the external state.
By the assumption of a continuous bottom topography at the physical boundary, the external total water height uses the internal bottom value.
Also, the congruence transformation $\TMat$ in \eqref{eq:G_ansatz}, and thus the scaling $\alpha$, is evaluated with the internal state.
Any choice of $\Gvec$ leads to the bound \eqref{eq:generic_bound3}; however, \eqref{eq:G_ansatz} ensures that $\Gvec = \sqrtLambM\Wminus$ when the external state equals the internal state, which is the key to consistency of the resulting boundary fluxes.

The signs of the entries in \eqref{eq:switch-matrix} progress through four states depending on the direction and magnitude of the normal velocity:
\begin{itemize}
    \item Supercritical outflow where $v_n > 0$ and $|v_n| > c$ yields zero negative values and needs no penalty term.
    \item Subcritical outflow where $v_n > 0$ and $|v_n| < c$ yields one negative value and needs one penalty term.
    \item Subcritical inflow where $v_n < 0$ and $|v_n| < c$ yields two negative values and needs two penalty terms.
    \item Supercritical inflow where $v_n < 0$ and $|v_n| > c$ yields three negative values and needs three penalty terms.
\end{itemize}
In the coming sections, we state the boundary fluxes for each regime.
They use the scaling $\alpha$ from \eqref{eq:alpha_rational} and the auxiliary quantities
\begin{equation}
    \label{eq:aux_vars}
    \begin{aligned}
        c = \sqrt{gh}, \quad
        \cext = \sqrt{g\hext}, \quad
        H &= h + b, \quad
        \Hext = \hext + b, \quad
        \geo{h} = \sqrt{h\hext},\\
        \vnext &= n_1 v_1^\ext + n_2 v_2^\ext, \quad
        \vtext = -n_2 v_1^\ext + n_1 v_2^\ext,
    \end{aligned}
\end{equation}
together with geometric means of the eigenvalues, which depend on the flow regime.

\begin{remark}\label{rem:switch}
The flow regime is determined pointwise from the internal state, so it may change from one boundary node to the next, e.g., between subcritical outflow and inflow when $v_n$ changes sign along a boundary.
This does not compromise the bound \eqref{eq:generic_bound3}.
Each boundary flux guarantees that the boundary contribution in \eqref{eq:bndyContrib} is bounded from below by $-\Gvec^T\Gvec$ at the node where it is evaluated, and the boundary quadrature of the DGSEM is diagonal with positive weights.
Hence the bound holds for the discrete boundary integral irrespective of which regime is active at each node.
Moreover, for boundary data with $\vnext = 0$ the subcritical outflow and inflow fluxes coincide as $v_n \to 0$, so that the switch is continuous. For general data a bounded jump of order $|\vnext|$ remains at $v_n = 0$.
\end{remark}

\subsection{Supercritical outflow numerical boundary flux}\label{sec:supercrit-outflow}

For supercritical outflow we have $\IMinus = \text{diag}(0,\,0,\,0)$ and no penalty terms are required.
It is a so-called ``free'' boundary where all information comes from the interior of the domain~\cite{toro2013riemann,bristeau2001boundary}.
We choose
\begin{equation}
    \label{eq:supercrit-outflow}
    \statevec{F}^*_n(\Uvec, \Uext)
    =
    \statevec{F}_n(\Uvec),
\end{equation}
so that the penalty term at the boundary in \eqref{eq:bndyContrib} vanishes.
In practice, \textit{any} consistent numerical flux function can be used to create \eqref{eq:supercrit-outflow} by choosing $\Uext = \Uvec$.

\subsection{Subcritical outflow numerical boundary flux}\label{sec:subcrit-outflow}

For subcritical outflow we have $v_n > 0$ and $v_n < c$ such that
\begin{equation}
    \IMinus = \text{diag}(1,\,0,\,0),
    \quad
    \absLambM = \text{diag}(c - v_n,\,0,\,0),
    \quad
    \Wminus = \frac{1}{2\sqrt{g}}\begin{pmatrix}
        \alpha g H - c v_n\\[0.1cm]
        0\\[0.1cm]
        0
    \end{pmatrix}.
\end{equation}
The numerical boundary flux function for subcritical outflow that recovers the action of the stable SAT \eqref{eq:swe_relation2} is
\begin{equation}
    \label{eq:subcrit-outflow}
    \statevec{F}^*_n(\Uvec, \Uext)
      =
      \begin{pmatrix}
      \frac{\alpha}{2} h v_n + (1-\alpha)h c + \frac{\alpha}{2 g}c v_n^2
      - \frac{\alpha^2}{2}\geo{\lambda_1}\Hext
      + \frac{\alpha}{2g}\geo{\lambda_1} \cext \vnext\\\hdashline
      \left(\frac{\alpha}{4} + \frac{1}{2}\right) h v_1 v_n + \frac{1 - \alpha}{2} h c v_1 + \frac{\alpha}{4g} c v_1 v_n^2
         + (1-\alpha)\frac{g h^2}{2} n_1\\[0.1cm]
         + \frac{h v_n}{2} ((1+\alpha)c - v_n) n_1 - \frac{\alpha}{2}c\,b\,(c - v_n) n_1
         - \frac{\alpha^2}{4}\geo{\lambda_1} v_1\Hext\\[0.1cm]
         + \frac{\alpha}{4g}\geo{\lambda_1}\cext v_1 \vnext
         + \frac{\alpha}{2}\geo{\lambda_1}\, c\,\Hext n_1
         - \frac{1}{2}\geo{\lambda_1}\geo{h}\vnext n_1\\\hdashline
      \left(\frac{\alpha}{4} + \frac{1}{2}\right) h v_2 v_n + \frac{1 - \alpha}{2} h c v_2 + \frac{\alpha}{4g} c v_2 v_n^2
         + (1-\alpha)\frac{g h^2}{2} n_2\\[0.1cm]
         + \frac{h v_n}{2} ((1+\alpha)c - v_n) n_2 - \frac{\alpha}{2}c\,b\,(c - v_n) n_2
         - \frac{\alpha^2}{4}\geo{\lambda_1} v_2\Hext\\[0.1cm]
         + \frac{\alpha}{4g}\geo{\lambda_1}\cext v_2 \vnext
         + \frac{\alpha}{2}\geo{\lambda_1}\, c\,\Hext n_2
         - \frac{1}{2}\geo{\lambda_1}\geo{h}\vnext n_2
      \end{pmatrix}
\end{equation}
with the auxiliary quantities \eqref{eq:aux_vars} and the geometric mean $\geo{\lambda_1} = \sqrt{(c - v_n) (\cext -\vnext)}$.
The details on the derivation of this boundary flux are given in~\ref{app:subcrit-outflow}.
The flux \eqref{eq:subcrit-outflow} is consistent, which can be shown by taking $\Uext = \Uvec$ and using \eqref{eq:alpha_identity}.
For $b\equiv 0$ the flux \eqref{eq:subcrit-outflow} reduces to the subcritical outflow flux of~\cite{winters2026numerical}.

\subsection{Subcritical inflow numerical boundary flux}\label{sec:subcrit-inflow}

For subcritical inflow we have $v_n < 0$ and $|v_n| < c$ such that
\begin{equation}
    \IMinus = \text{diag}(1,\,1,\,0),
    \quad
    \absLambM = \text{diag}(|v_n| + c,\,|v_n|,\,0),
    \quad
    \Wminus = \frac{1}{2\sqrt{g}}\begin{pmatrix}
        \alpha g H - c v_n\\[0.1cm]
        \sqrt{2}\, c\, v_\tau\\[0.1cm]
        0
    \end{pmatrix}.
\end{equation}
The numerical boundary flux function for subcritical inflow that recovers the action of the stable SAT \eqref{eq:swe_relation2} is
\begin{equation}
    \label{eq:subcrit-inflow}
      \statevec{F}^*_n(\Uvec, \Uext)
      =
      \begin{pmatrix}
      \frac{\alpha}{2} h v_n + (1-\alpha)h c + \frac{\alpha}{2 g}c v_n^2
      - \frac{\alpha^2}{2}\geo{\lambda_1}\Hext
      + \frac{\alpha}{2g}\geo{\lambda_1} \cext \vnext\\\hdashline
      \left(\frac{\alpha}{4} - \frac{1}{2}\right) h v_1 v_n + \frac{1 - \alpha}{2} h c v_1 + \frac{\alpha}{4g} c v_1 v_n^2
         + (1-\alpha)\frac{g h^2}{2} n_1\\[0.1cm]
         + \frac{h v_n}{2} ((1+\alpha)c + v_n) n_1 - \frac{\alpha}{2}c\,b\,(c - v_n) n_1
         - \frac{\alpha^2}{4}\geo{\lambda_1} v_1\Hext\\[0.1cm]
         + \frac{\alpha}{4g}\geo{\lambda_1}\cext v_1 \vnext
         + \frac{\alpha}{2}\geo{\lambda_1}\, c\,\Hext n_1
         - \frac{1}{2}\geo{\lambda_1}\geo{h}\vnext n_1\\[0.1cm]
         + \geo{\lambda_2}\geo{h}\vtext n_2\\\hdashline
      \left(\frac{\alpha}{4} - \frac{1}{2}\right) h v_2 v_n + \frac{1 - \alpha}{2} h c v_2 + \frac{\alpha}{4g} c v_2 v_n^2
         + (1-\alpha)\frac{g h^2}{2} n_2\\[0.1cm]
         + \frac{h v_n}{2} ((1+\alpha)c + v_n) n_2 - \frac{\alpha}{2}c\,b\,(c - v_n) n_2
         - \frac{\alpha^2}{4}\geo{\lambda_1} v_2\Hext\\[0.1cm]
         + \frac{\alpha}{4g}\geo{\lambda_1}\cext v_2 \vnext
         + \frac{\alpha}{2}\geo{\lambda_1}\, c\,\Hext n_2
         - \frac{1}{2}\geo{\lambda_1}\geo{h}\vnext n_2\\[0.1cm]
         - \geo{\lambda_2}\geo{h}\vtext n_1
    \end{pmatrix}
\end{equation}
with the auxiliary quantities \eqref{eq:aux_vars} and the geometric means
\begin{equation}
    \geo{\lambda_1} = \sqrt{(|v_n| + c) (|\vnext| + \cext)}, \quad
    \geo{\lambda_2} = \sqrt{|v_n| |\vnext|}.
\end{equation}
The details on the derivation of this boundary flux are given in~\ref{app:subcrit-inflow}.
The flux \eqref{eq:subcrit-inflow} is consistent and reduces to the subcritical inflow flux of~\cite{winters2026numerical} for $b\equiv 0$.
We note that the first components of the subcritical outflow \eqref{eq:subcrit-outflow} and inflow \eqref{eq:subcrit-inflow} fluxes have the identical form.
They only differ in the definition of the geometric mean $\geo{\lambda_1}$.%

\subsection{Supercritical inflow numerical boundary flux}\label{sec:supercrit-inflow}

For supercritical inflow we have $v_n < 0$ and $|v_n| > c$ such that
\begin{equation}
    \IMinus = \text{diag}(1,\,1,\,1),
    \quad
    \absLambM = \text{diag}(|v_n| + c,\,|v_n|,\,|v_n| - c),
    \quad
    \Wminus = \frac{1}{2\sqrt{g}}\begin{pmatrix}
        \alpha g H - c v_n\\[0.1cm]
        \sqrt{2}\, c\, v_\tau\\[0.1cm]
        \alpha g H + c v_n
    \end{pmatrix}.
\end{equation}
The numerical boundary flux function for supercritical inflow that recovers the action of the stable SAT \eqref{eq:swe_relation2} is
\begin{equation}
    \label{eq:supercrit-inflow}
      \statevec{F}^*_n(\Uvec, \Uext)
      =
      \begin{pmatrix}
      (\alpha - 1) h v_n
      + \lambda^{-}\frac{\alpha}{2g}\cext\vnext
      - \lambda^{+}\frac{\alpha^2}{2}\Hext\\\hdashline
      \left(\frac{\alpha}{2} - 1\right) h v_1 v_n
         + \frac{g h^2}{2} n_1 - \alpha g h H n_1
         - \lambda^{+}\frac{\alpha^2}{4}\, v_1\Hext
         + \lambda^{-}\frac{\alpha}{4g}\cext v_1\vnext\\[0.1cm]
         + \lambda^{-}\frac{\alpha}{2}\, c\,\Hext n_1
         - \lambda^{+}\frac{1}{2}\geo{h}\vnext n_1
         + \geo{\lambda_2}\geo{h}\vtext n_2\\\hdashline
      \left(\frac{\alpha}{2} - 1\right) h v_2 v_n
         + \frac{g h^2}{2} n_2 - \alpha g h H n_2
         - \lambda^{+}\frac{\alpha^2}{4}\, v_2\Hext
         + \lambda^{-}\frac{\alpha}{4g}\cext v_2\vnext\\[0.1cm]
         + \lambda^{-}\frac{\alpha}{2}\, c\,\Hext n_2
         - \lambda^{+}\frac{1}{2}\geo{h}\vnext n_2
         - \geo{\lambda_2}\geo{h}\vtext n_1
    \end{pmatrix}
\end{equation}
with the auxiliary quantities \eqref{eq:aux_vars} and the geometric means
\begin{equation}
    \begin{aligned}
        \geo{\lambda_1} &= \sqrt{(|v_n| + c) (|\vnext| + \cext)}, \quad
        \geo{\lambda_2} = \sqrt{|v_n| |\vnext|},\\
        \geo{\lambda_3} &= \sqrt{(|v_n| - c) (|\vnext| - \cext)},\quad
        \lambda^{\pm} = \geo{\lambda_1} \pm \geo{\lambda_3}.
    \end{aligned}
\end{equation}
The details on the derivation of this boundary flux are given in~\ref{app:supercrit-inflow}.
The flux \eqref{eq:supercrit-inflow} is consistent and reduces to the supercritical inflow flux of~\cite{winters2026numerical} for $b\equiv 0$.

\begin{remark}
Consistency of the boundary fluxes has an important practical consequence for well-balancedness.
If the external data is the lake-at-rest state itself, i.e., $\Hext = H = \text{const}$ and $\spacevec{v}^{\ext} = \spacevec{v} = 0$, then $\statevec{F}^*_n(\Uvec,\Uext) = \statevec{F}_n(\Uvec)$.
Together with the vanishing nonconservative surface term for a continuous bottom, the boundary treatment does not perturb a well-balanced interior discretization~\cite{wintermeyer2017entropy}.
This is confirmed numerically in Section~\ref{sec:geo-bottom}.
\end{remark}

\begin{remark}\label{rem:compact}
For an implementation it can be convenient to evaluate the relation \eqref{eq:swe_relation2} directly.
With the data \eqref{eq:G_ansatz}, all boundary fluxes of this section are contained in
\begin{equation}
    \label{eq:compact_flux}
    \statevec{F}^*_n = \statevec{F}_n + 2\,\invMMatT\,\NMat^T\,\SMat\,\TMat\,\IMinus\left(\absLambM\Wminus - \sqrt{\absLambM\,\absLambMExt}\,\WminusExt\right),
\end{equation}
where the internal eigenvalues select the flow regime through $\IMinus$.
Thus, a single function covers all four flow regimes, as the penalty term vanishes for supercritical outflow.
For $b \equiv 0$ it also contains the boundary fluxes of~\cite{winters2026numerical}.
Together with \eqref{eq:alpha_rational} this matrix form contains no division by the total water height $H$.
Further, $\absLambMExt$ contains the absolute value of the external eigenvalues, so \eqref{eq:compact_flux} remains well-defined if the internal and external states are in different flow regimes, e.g., for a supercritical internal inflow state and external data at rest.
\end{remark}

\section{Numerical results}\label{sec:numerical}

We apply the novel boundary flux functions derived in Section~\ref{sec:swe-fluxes} to the shallow water equations with a non-constant bottom topography.
We compare against standard numerical flux functions that weakly impose the boundary conditions from the linear analysis~\cite{oliger1978,shallowwaterbook}, e.g., the local Lax-Friedrichs (LLF) or Harten-Lax-van Leer (HLL)~\cite{harten1983upstream} fluxes.
We stress that, in contrast to the novel boundary fluxes and to the best of our knowledge, no bound on the entropy in terms of data is known for these standard fluxes at open boundaries of the shallow water equations.

The spatial discretizations for the split form DGSEM are available in Trixi.jl~\cite{ranocha2022adaptive,schlottkelakemper2021purely} and TrixiShallowWater.jl~\cite{winters2025trixi}.
Unless stated otherwise, we use the following setup.
In the volume we use the entropy conservative and well-balanced two-point flux together with the nonconservative two-point flux of~\cite{wintermeyer2017entropy}.
For time integration we use CFL-based time stepping with the five-stage, fourth-order explicit Runge-Kutta method of Carpenter and Kennedy~\cite{Carpenter&Kennedy:1994} implemented in OrdinaryDiffEq.jl~\cite{rackauckas2017differentialequations}.
The unstructured curvilinear mesh of the first test was constructed with HOHQMesh~\cite{kopriva2024hohqmesh:joss,kopriva2024hohqmeshjl}.
All source code required to reproduce the numerical experiments is available online in our reproducibility repository~\cite{winters2026bottomRepro}.

\subsection{Manufactured solution over a non-constant bottom}

\begin{figure}[!ht]
   \centering
    \subfloat[Domain and boundary types]
    {
        \includegraphics[width=0.42\textwidth]{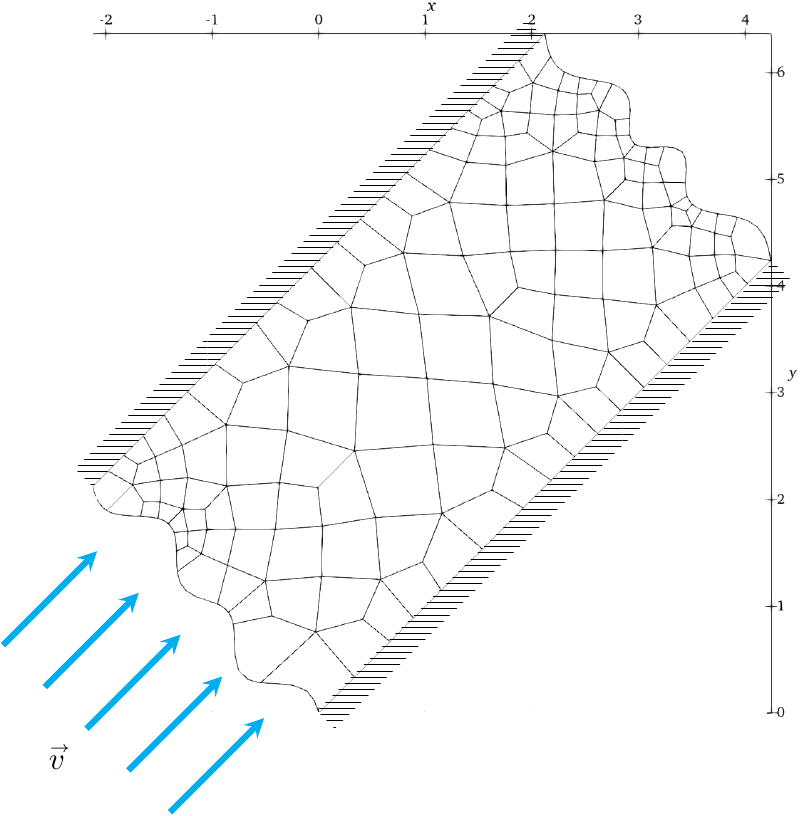}
    }
    \hspace*{0.5cm}
    \subfloat[Bottom topography \eqref{eq:mms_bottom} for $H_0 = 5$]
    {
        \includegraphics[width=0.42\textwidth]{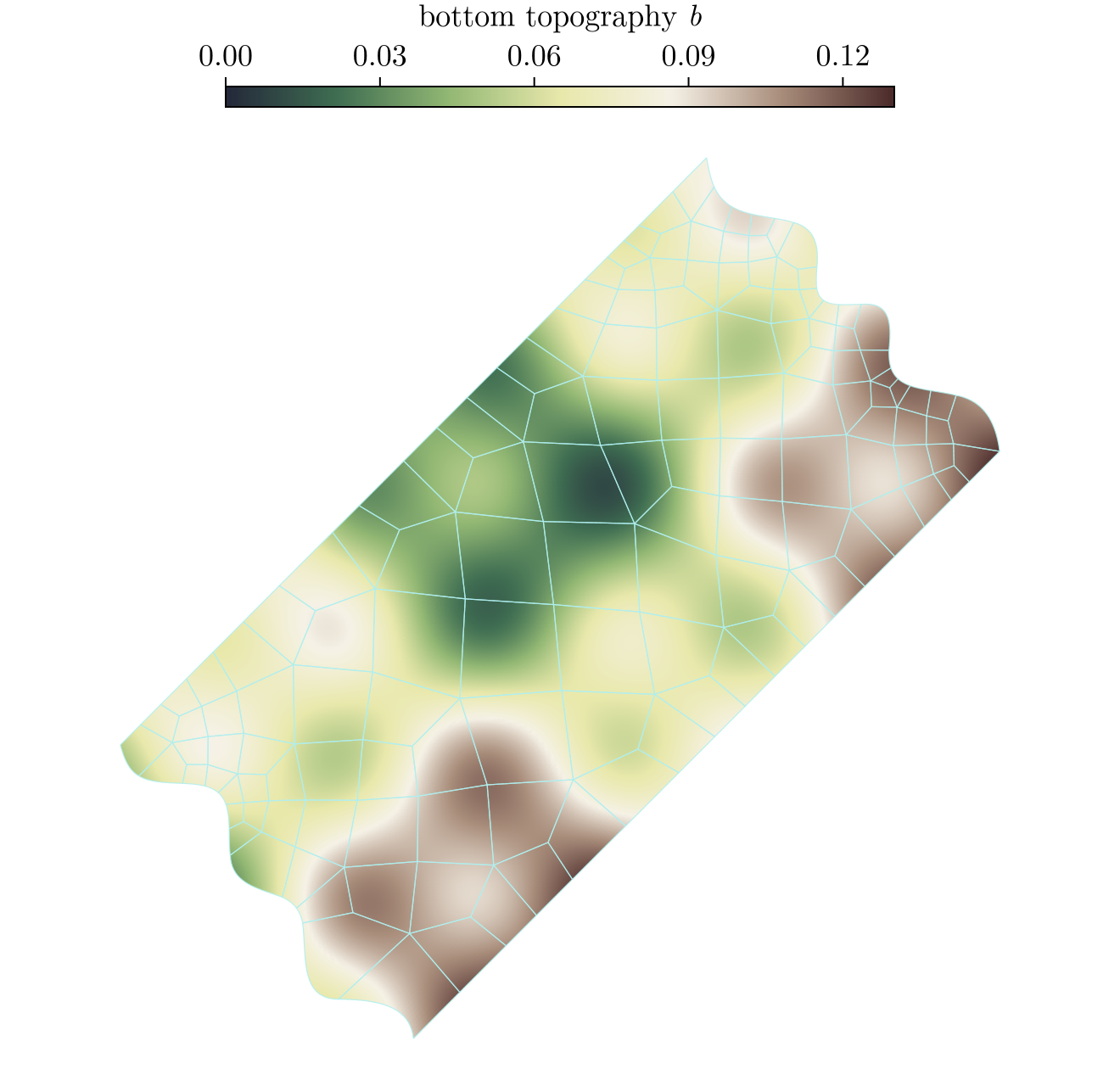}
    }
    \caption{Domain for the manufactured solution of the shallow water equations. A constant velocity through a channel with a perturbation in total water height over curved inflow/outflow boundaries and slip walls.}
    \label{fig:setup}
\end{figure}

We revisit the slanted channel configuration from~\cite{winters2026numerical}, through which a Gaussian pulse in the total water height propagates, and now place it over a non-constant bottom topography.
The inflow boundary is the bottom portion of the channel and the outflow boundary is the top portion of the channel.
The edges of the channel are non-penetrating slip walls.
A visualization of the domain together with the unstructured mesh of 140 curved quadrilateral elements and the bottom topography is given in Figure~\ref{fig:setup}.

The manufactured solution in terms of the total water height and velocities is
\begin{equation}
    \label{eq:mms_swe}
    \begin{pmatrix}
        H\\[0.1cm]v_1\\[0.1cm]v_2
    \end{pmatrix}
        =
        \begin{pmatrix}
            \frac{1}{2g}\left(H_0 + A_0\,\text{exp}\left(-\sigma\left(\left(x - \frac{t}{\sqrt{2}} - x_0\right)^2 + \left(y - \frac{t}{\sqrt{2}} - y_0\right)^2\right)\right)\right)\\[0.1cm]
            \frac{1}{\sqrt{2}}\\[0.1cm]
            \frac{1}{\sqrt{2}}
        \end{pmatrix},
\end{equation}
with $g=9.81$, $A_0 = 1$, $\sigma = 8$, $x_0 = -2\sqrt{2}$, and $y_0 = -1/\sqrt{2}$, over the bottom topography
\begin{equation}
    \label{eq:mms_bottom}
    b(x,y) = \frac{3 H_0}{32}\,\frac{1}{2g}\left(3 + \sin(\pi x)\cos(\pi y) + \sin(x + y) + \cos(x - y)\right).
\end{equation}
The water height is $h = H - b$.
As the velocity is constant and the total water height is advected with this velocity, the manufactured solution introduces the source term, which is added to the right-hand side of \eqref{eq:swe_balance},
\begin{equation}
    \label{eq:mms_swe_source}
    \statevec{s}_{\text{MS}}(x,y,t)
    =
    \begin{pmatrix}
        -\spacevec{v}\cdot\spacevec\nabla b\\[0.1cm]
        -v_1\,\spacevec{v}\cdot\spacevec\nabla b + g h H_x\\[0.1cm]
        -v_2\,\spacevec{v}\cdot\spacevec\nabla b + g h H_y
    \end{pmatrix}.
\end{equation}
The real constant $H_0$ is left free to adjust the manufactured solution between the subcritical and supercritical flow regimes.
Note that the local normal Froude number now also varies due to the bottom topography, as the water height $h = H - b$ changes over the domain even for a constant total water height.

We use polynomial degree $N=5$ in each element, $\text{CFL}=0.9$, and the final time $t_{\text{end}}=11$, which corresponds to the Gaussian pulse entering, propagating through, and exiting the domain.

\paragraph{Subcritical flow}
We take $H_0 = 5$ in \eqref{eq:mms_swe} so that the flow is subcritical throughout the domain and the fluxes \eqref{eq:subcrit-inflow} and \eqref{eq:subcrit-outflow} are exercised.
Over the simulation, the normal Froude number $\text{Fr}_n = |v_n|/\sqrt{gh}$ ranges in $[0.49, 0.78]$ at the inflow boundary and in $[0.44, 0.87]$ at the outflow boundary.
With the novel boundary fluxes we use the entropy conservative and well-balanced flux of~\cite{wintermeyer2017entropy} at interior element interfaces, so that the only dissipation in the approximation is introduced by the novel boundary fluxes.

We compare against the LLF and HLL fluxes that weakly impose the linearized boundary conditions~\cite{oliger1978,shallowwaterbook}. At inflow the velocity comes from the external data and the water height from the internal solution, whereas at outflow the water height comes from the external data and the velocity from the internal solution.
In both cases the bottom topography is taken from the internal solution.
We combine these boundary treatments either with the same dissipative Riemann solver at all interior element interfaces, or with the entropy conservative interior flux used together with the novel boundary fluxes.

\begin{figure}[!htbp]
   \centering
    \subfloat[Novel fluxes \eqref{eq:subcrit-inflow} and \eqref{eq:subcrit-outflow}, $t\approx 4.1$]
    {
        \includegraphics[width=0.47\textwidth]{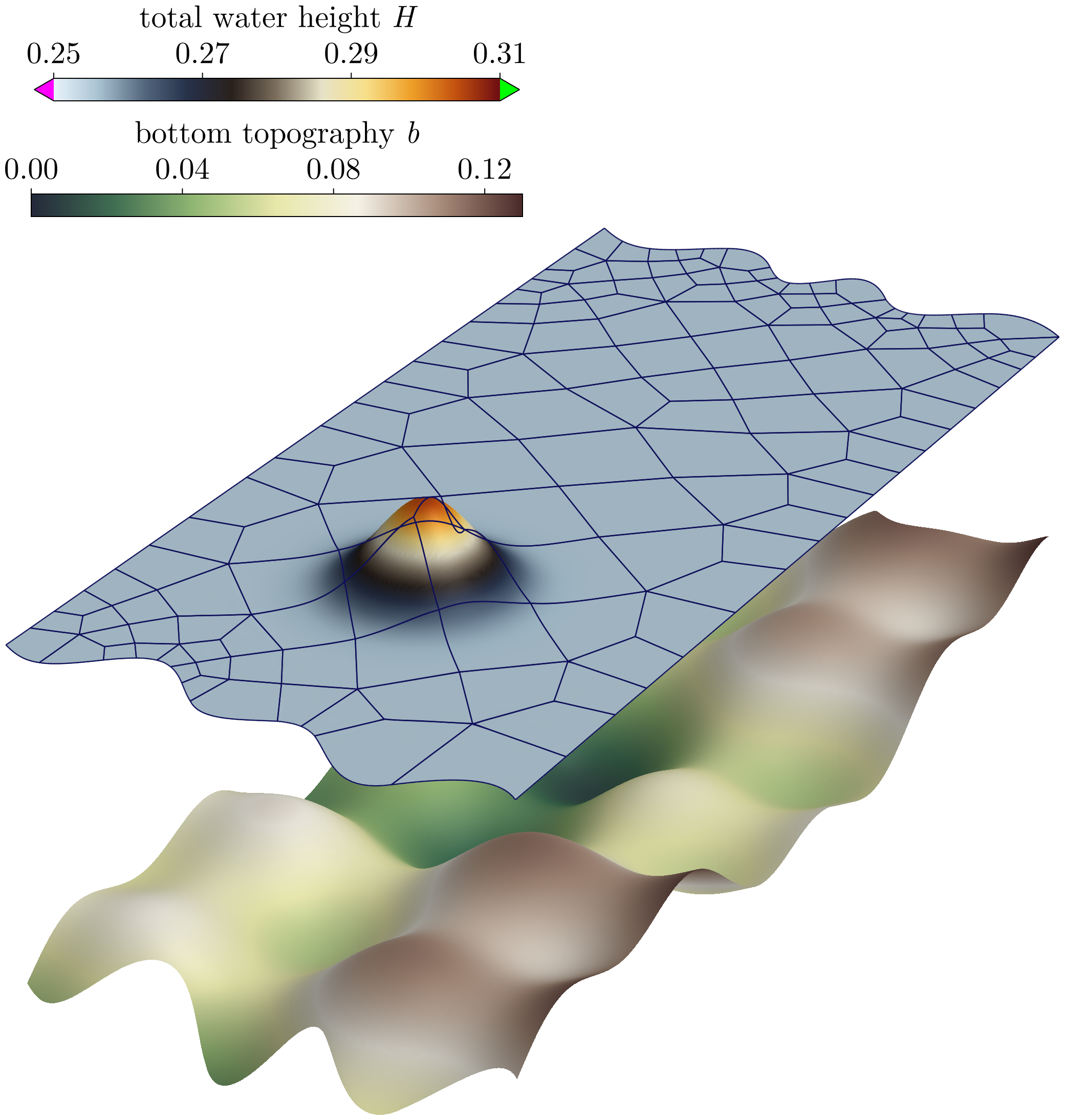}
    }
    \hfill
    \subfloat[HLL boundary and interior fluxes, $t\approx 4.1$]
    {
        \includegraphics[width=0.47\textwidth]{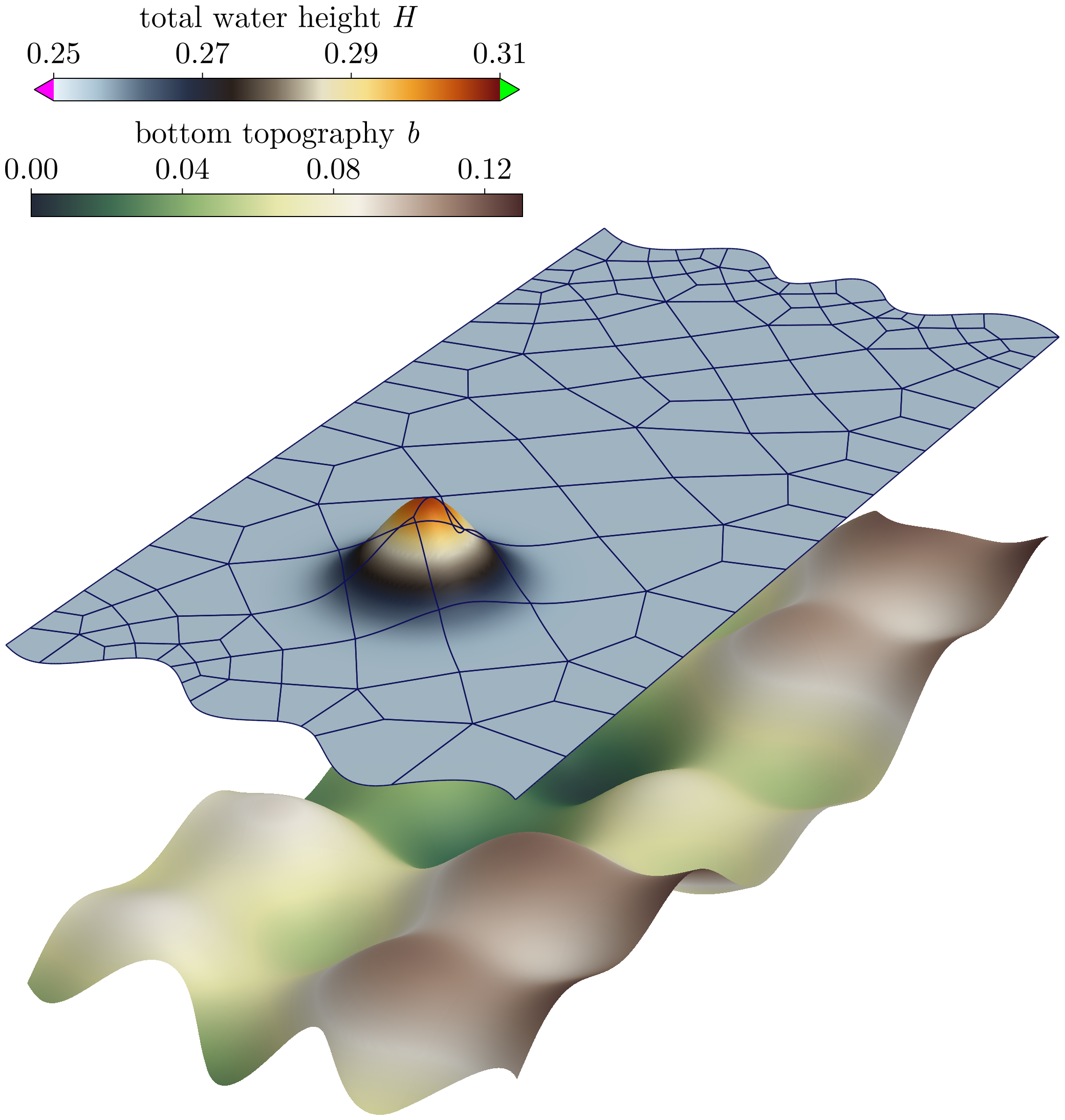}
    }
    \\
    \subfloat[HLL boundary, entropy conservative interior, $t\approx 1.88$]
    {
        \includegraphics[width=0.47\textwidth]{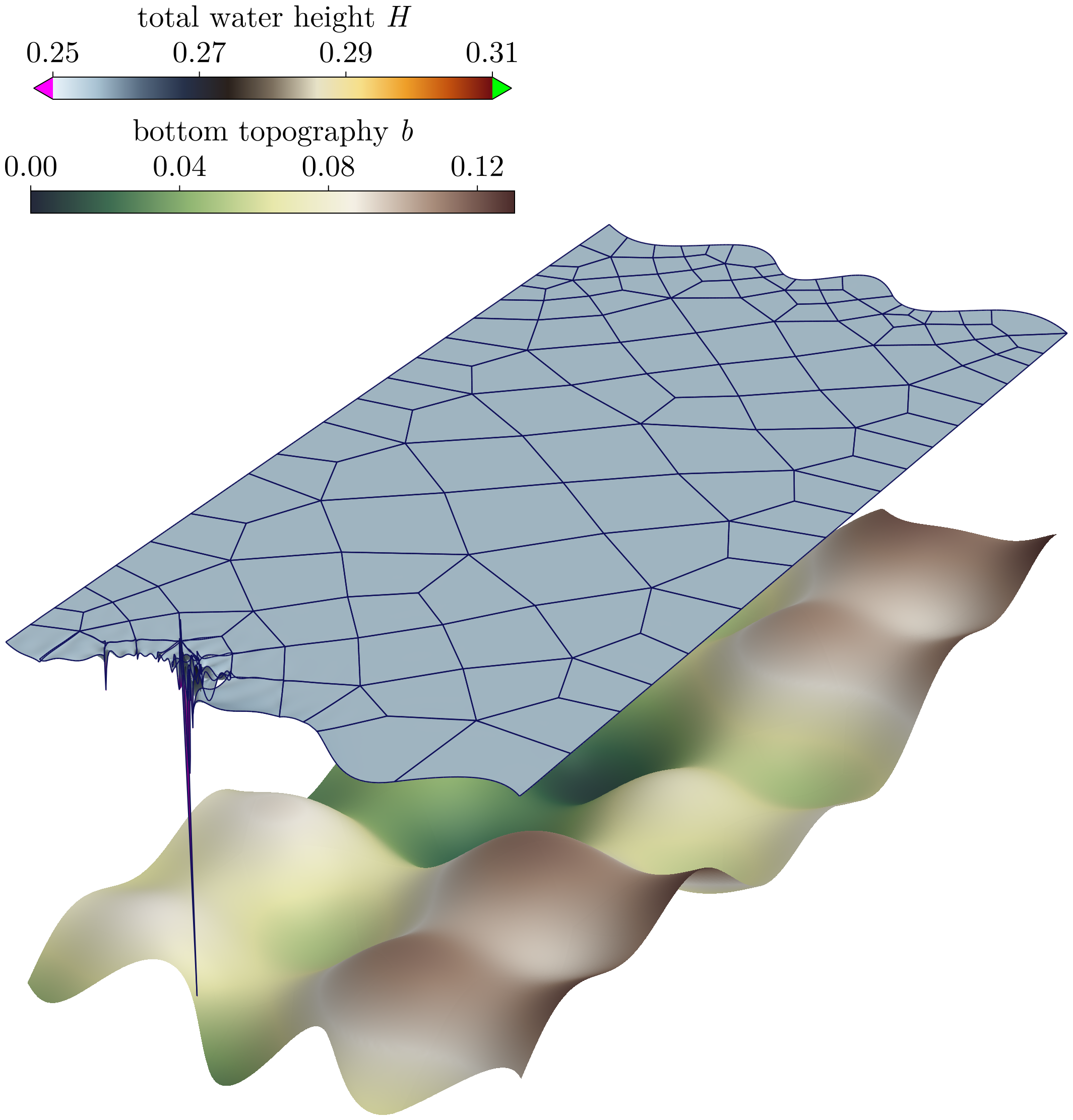}
    }
    \hfill
    \subfloat[LLF boundary and interior fluxes, $t\approx 1.07$]
    {
        \includegraphics[width=0.47\textwidth]{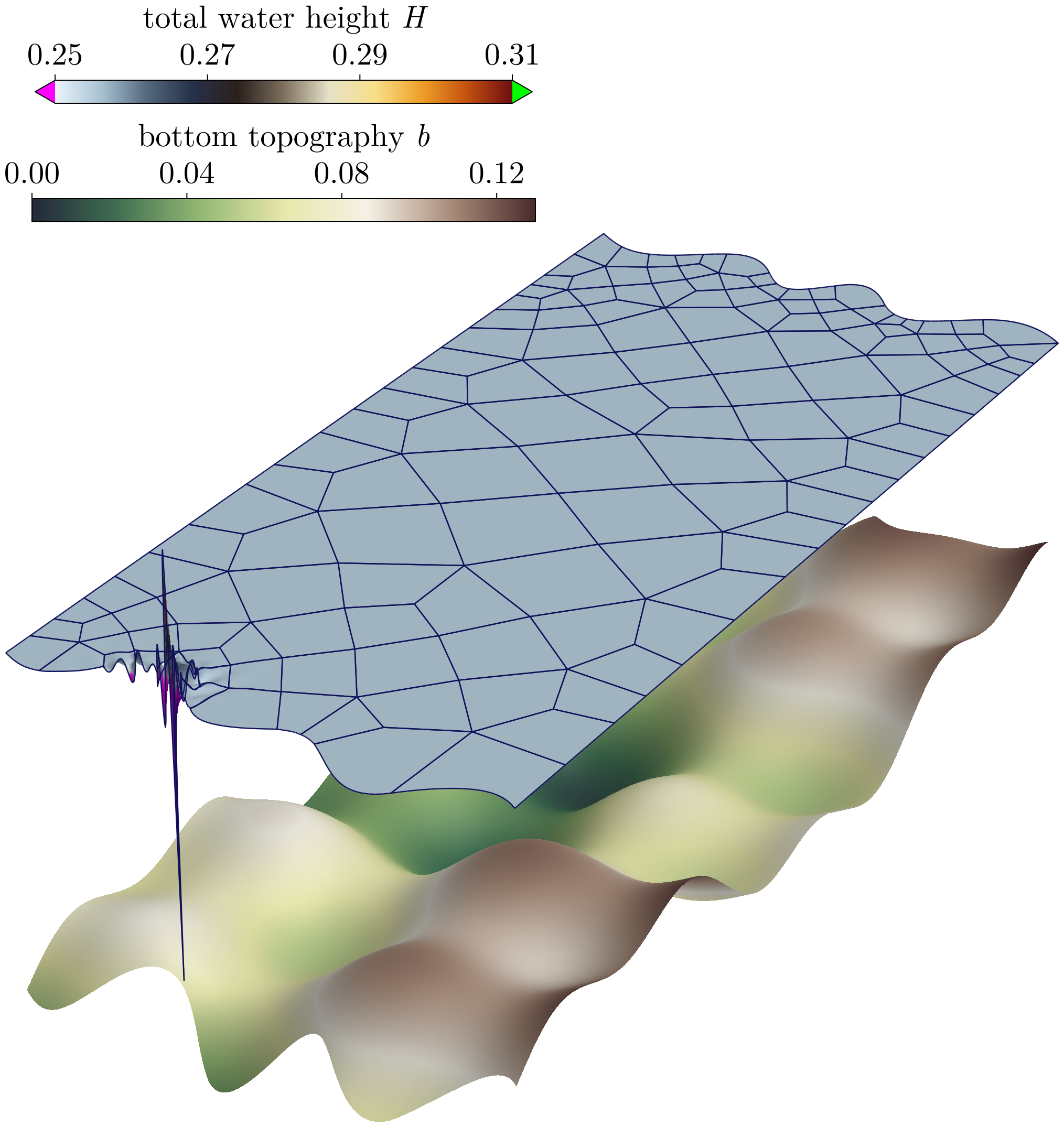}
    }
    \caption{Manufactured solution \eqref{eq:mms_swe} over the bottom topography \eqref{eq:mms_bottom} in the subcritical regime ($H_0=5$). The total water height and the bottom topography are extruded with the same vertical exaggeration. (a) and (b) run to the final time and are shown at $t\approx 4.1$. (c) and (d) show the last state before the simulation crashes, with the instability at the curved inflow boundary. Values below (above) the color range of the total water height are shown in magenta (green), as indicated by the triangles of the color bar.}
    \label{fig:subcrit_2d}
\end{figure}

\begin{figure}[!ht]
   \centering
    \subfloat[Subcritical, $H_0 = 5$]
    {
        \includegraphics[width=0.49\textwidth]{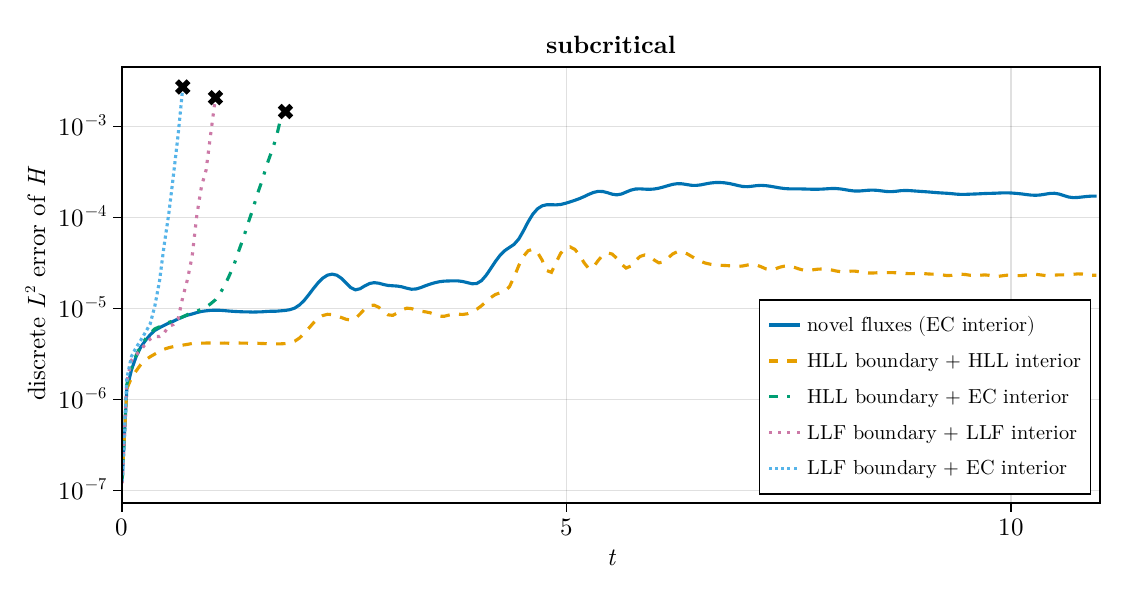}
    }
    \subfloat[Supercritical, $H_0 = 0.5$]
    {
        \includegraphics[width=0.49\textwidth]{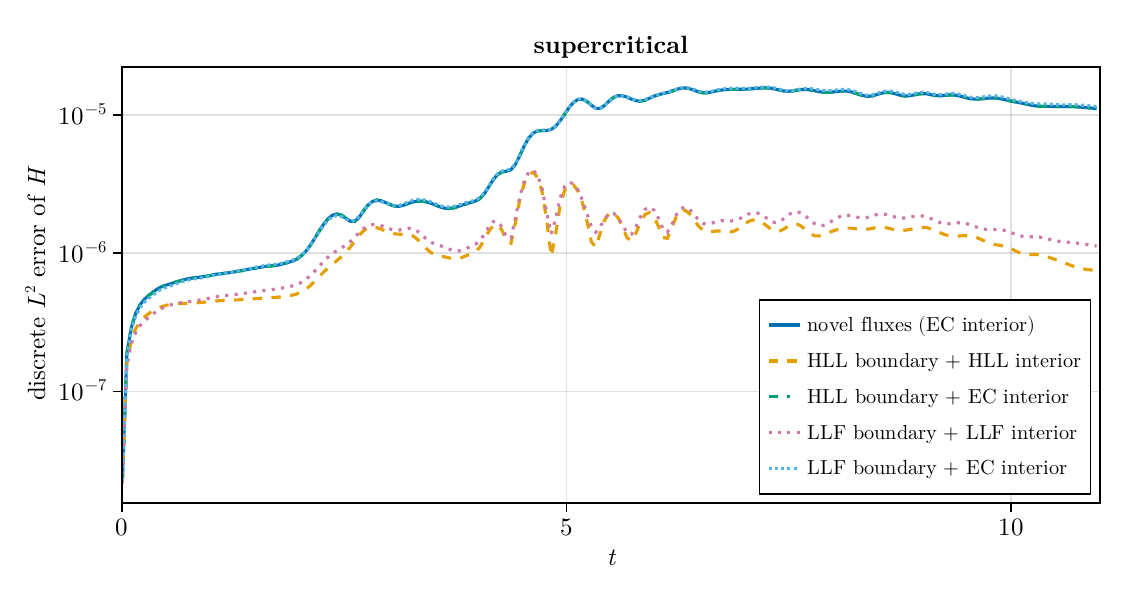}
    }
    \caption{Discrete $L^2$ error of the total water height for the manufactured solution over time. A cross marks the time at which a simulation crashes. In (b) the three variants with the entropy conservative (EC) interior flux lie on top of each other.}
    \label{fig:mms_error}
\end{figure}

The novel boundary fluxes run to the final time.
The discrete $L^2$ error of the total water height remains below $3\cdot 10^{-4}$, see Figure~\ref{fig:mms_error}.
Among the four standard variants only HLL with HLL at the interior interfaces reaches the final time.
HLL combined with the entropy conservative interior flux crashes at $t \approx 1.88$, LLF with LLF at the interior interfaces crashes at $t \approx 1.07$, and LLF combined with the entropy conservative interior flux crashes at $t \approx 0.69$.
All three crashes originate at the curved inflow boundary, see Figure~\ref{fig:subcrit_2d}.
Reducing the time step to $\text{CFL}=0.1$ yields the same crash times ($t\approx 1.88$, $1.07$, and $0.69$), so the instabilities are not caused by the explicit time step restriction.
Note that the two LLF variants crash before the Gaussian pulse reaches the inflow boundary, i.e., while the external data at the inflow is still the steady background state over the variable bottom. The HLL variant with the entropy conservative interior flux crashes as the leading edge of the pulse, with an amplitude of about $10^{-3}A_0$, arrives at the inflow boundary.
The smaller error of the HLL/HLL variant in Figure~\ref{fig:mms_error} is due to the additional dissipation of the HLL flux at all interior interfaces, which the entropy conservative interior flux does not provide.
So, a dissipative Riemann solver like HLL \textit{might} stabilize a simulation, but there is no guarantee, whereas the novel boundary fluxes possess the bound \eqref{eq:generic_bound3}.

\begin{figure}[!ht]
   \centering
    \subfloat[Novel flux \eqref{eq:supercrit-inflow}]
    {
        \includegraphics[width=0.31\textwidth]{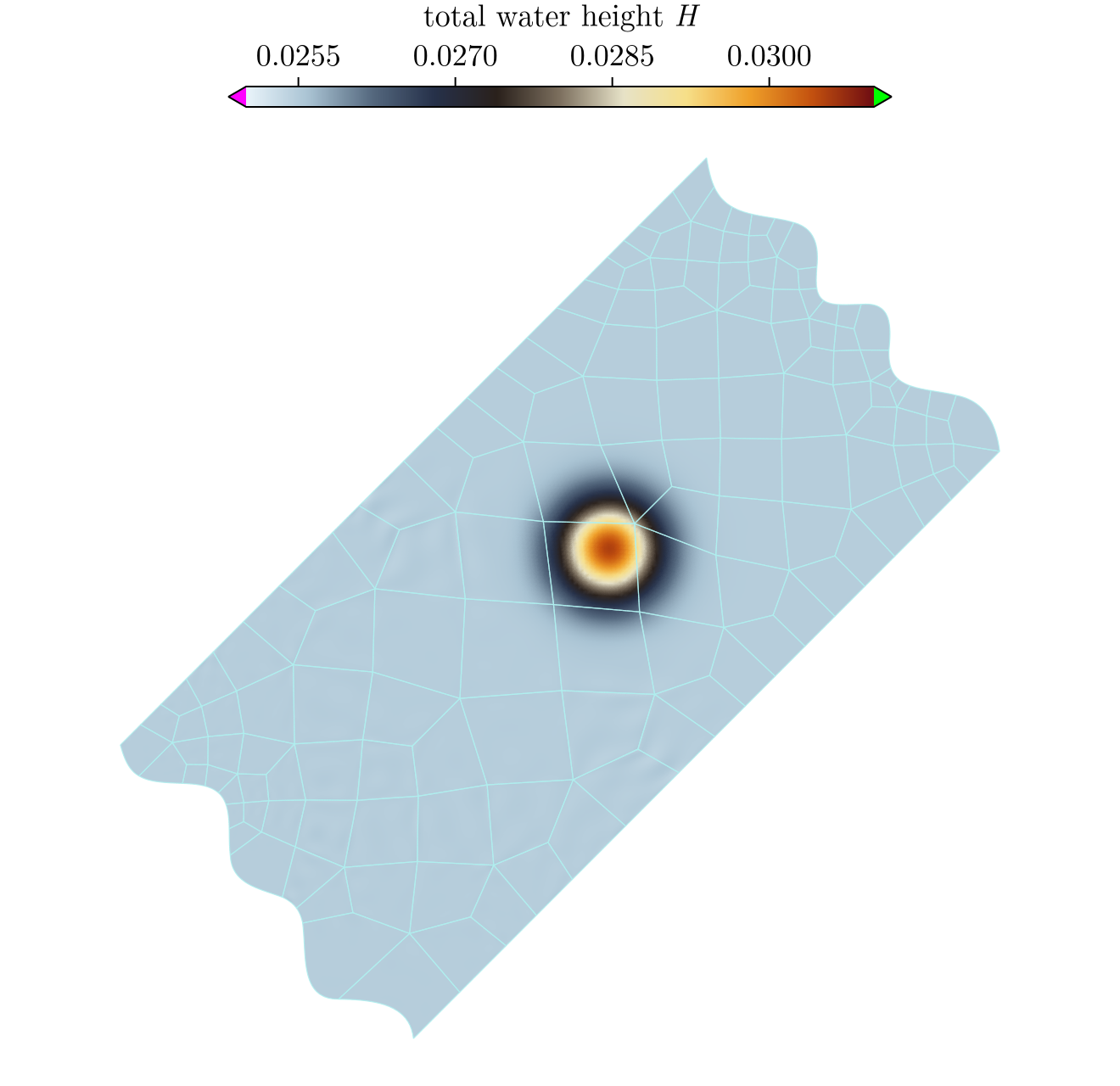}
    }
    \subfloat[HLL flux]
    {
        \includegraphics[width=0.31\textwidth]{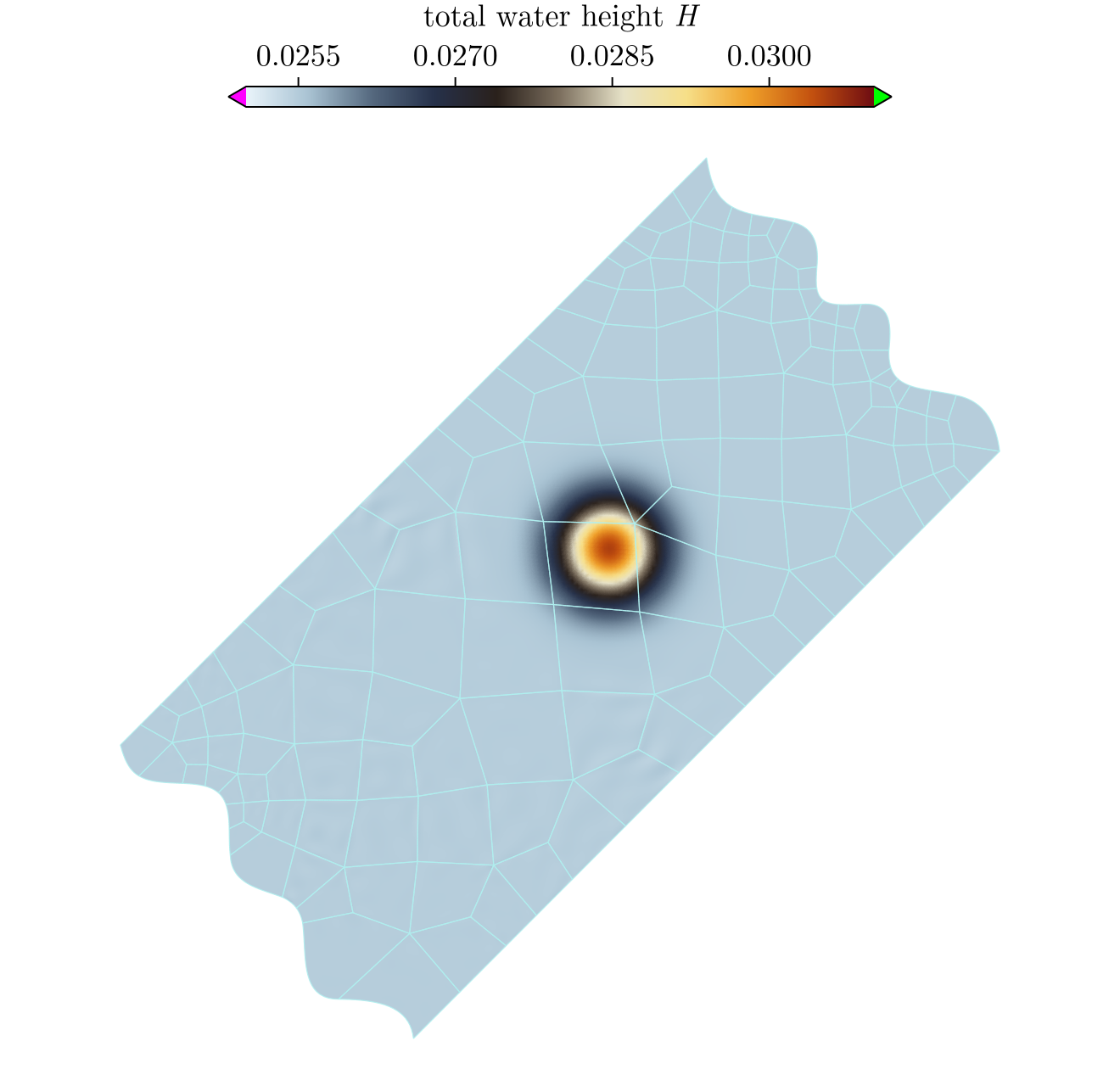}
    }
    \subfloat[LLF flux]
    {
        \includegraphics[width=0.31\textwidth]{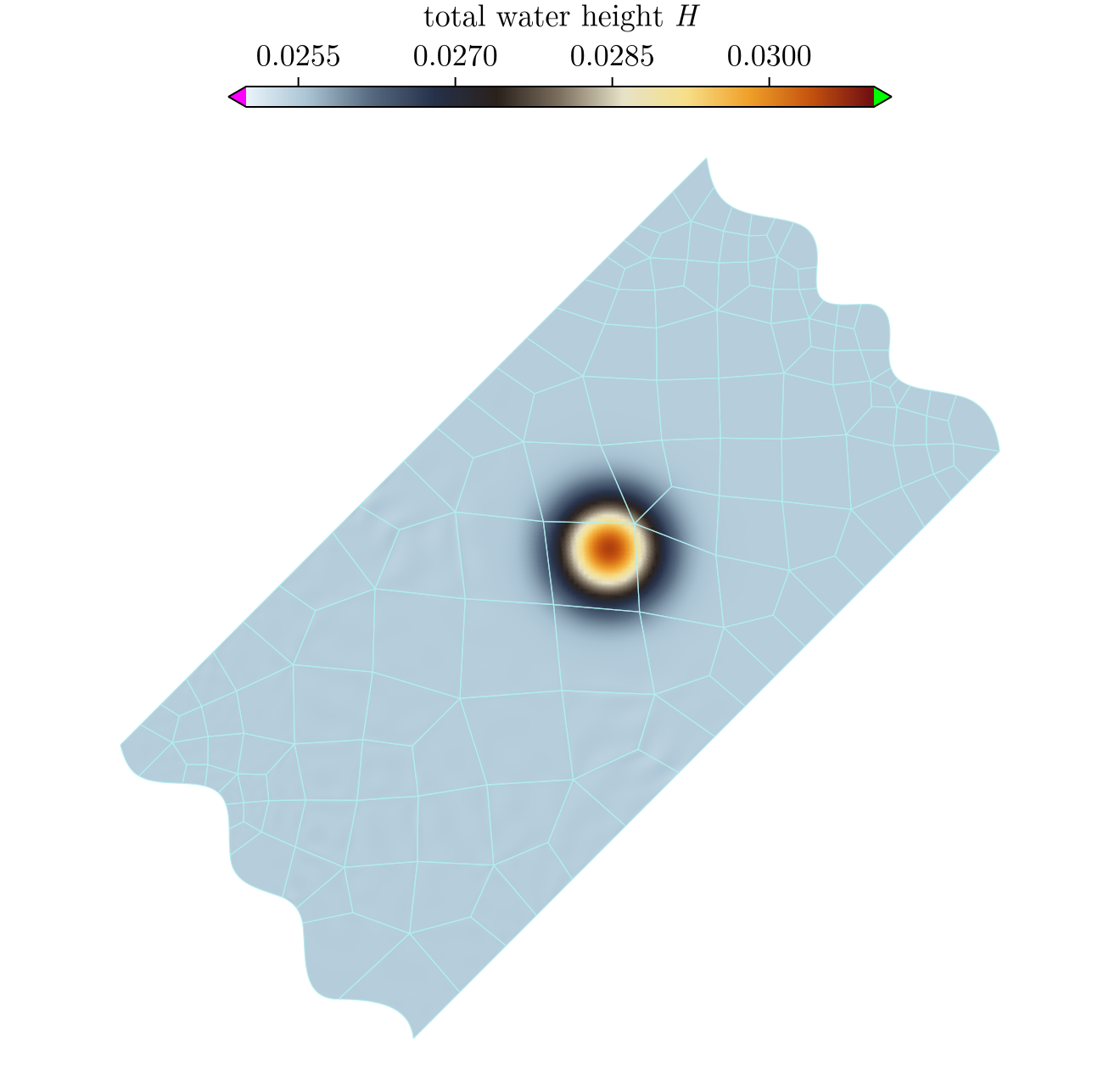}
    }
    \caption{Total water height of the manufactured solution \eqref{eq:mms_swe} in the supercritical regime ($H_0 = 0.5$) at $t\approx 6$ with the entropy conservative flux at interior interfaces. The supercritical outflow uses the internal solution in all three cases.}
    \label{fig:supercrit_2d}
\end{figure}

\paragraph{Supercritical flow}
We take $H_0 = 0.5$ so that the flow is supercritical at the inflow and outflow boundaries, and the fluxes \eqref{eq:supercrit-inflow} and \eqref{eq:supercrit-outflow} are exercised.
To keep the same relative size of the Gaussian pulse as in the subcritical case, we also scale its amplitude to $A_0 = H_0/5 = 0.1$.
The normal Froude number then ranges in $[1.54, 2.47]$ at the inflow boundary and in $[1.38, 2.74]$ at the outflow boundary.
All variants run to the final time, see Figures~\ref{fig:supercrit_2d} and~\ref{fig:mms_error}.
At a supercritical inflow all information comes from the external data, and at a supercritical outflow all information comes from the internal solution.
Accordingly, all three boundary treatments give practically identical results when combined with the entropy conservative interior flux; their $L^2$ errors agree to within $5\%$.
As in the subcritical case, the variants with dissipative Riemann solvers at all interior interfaces have a smaller error.

\subsection{Geostrophic adjustment over a sloping bottom}\label{sec:geo-bottom}

As a second test we consider the geostrophic adjustment problem of~\cite{kuo2000nonlinear,castro2008finite}.
An initially unbalanced elliptical mass anomaly adjusts under the Coriolis force, see~\cite{gill1982}, towards a rotating, balanced state, and gravity waves radiate outwards and must leave the domain through the open boundaries.
To exercise the bottom-dependent parts of the novel boundary fluxes, we modify the test case by placing it over a planar bottom.

We add the Coriolis source term
\begin{equation}
    \label{eq:coriolis}
    \statevec{s}_{\text{Cor}}
    =
    \begin{pmatrix}
        0 \\ -f h v_2 \\ f h v_1
    \end{pmatrix}
\end{equation}
to the left-hand side of \eqref{eq:swe_balance} with a constant Coriolis parameter $f = 1$.
The Coriolis term is skew-symmetric and does not affect the energy analysis of Section~\ref{sec:energy}.
The domain is $\Omega = [-10, 10]^2$ with $g = 1$.
The bottom rises linearly in the $x$-direction
\begin{equation}
    \label{eq:geo_bottom}
    b(x, y) = \frac{b_{\max}}{20}\,(x + 10),\qquad b_{\max} = 0.2,
\end{equation}
so that it is constant along the boundaries $x = \pm 10$ and varies linearly along the boundaries $y = \pm 10$.
In particular, the solution dependent scaling $\alpha$ \eqref{eq:alpha_rational} varies along the latter boundaries.
The initial condition places an elliptical perturbation in the total water height near the center of the domain
\begin{equation}
    \label{eq:geo-adjust-bottom}
    H = 1 + \frac{A_0}{2}\left(1 - \tanh\left(\frac{\sqrt{(\sqrt{\kappa}x)^2 + (y/\sqrt{\kappa})^2} - R_i}{R_E}\right)\right),
    \qquad h = H - b,
    \qquad v_1 = v_2 = 0,
\end{equation}
with $A_0 = 0.5$, $\kappa = 2.5$, $R_E = 0.1$, and $R_i = 1$~\cite{castro2008finite}.
Perturbing $H$ rather than $h$ ensures that the background state is a lake at rest and the slope does not generate waves.
At the open boundaries the external state is taken from \eqref{eq:geo-adjust-bottom}, which is the lake-at-rest steady state $\Hext = 1$, $\spacevec{v}^{\ext} = 0$ over the local bottom.

We use a $32\times 32$ Cartesian mesh with polynomials of degree $N = 8$, $\text{CFL} = 0.5$, and the final time $t_{\text{end}} = 100$.
At interior element interfaces we use the entropy conservative flux of~\cite{wintermeyer2017entropy}.
So, the only dissipation in the approximation comes from the novel boundary fluxes.
During the simulation the flow remains fully wet and subcritical, with $\min h \approx 0.645$ and a maximum Froude number $|\spacevec{v}|/\sqrt{gh} \approx 0.41$ over the entire domain and time interval.

\paragraph{Lake at rest}
Setting $A_0 = 0$ in \eqref{eq:geo-adjust-bottom} gives a lake at rest over the sloping bottom.
With the novel subcritical outflow flux \eqref{eq:subcrit-outflow} on all boundaries, the maximum ($L^\infty$) error at $t = 10$ is $3\cdot 10^{-13}$ in the water height and $2\cdot 10^{-11}$ in the momenta.
The latter is caused by round-off errors in the discrete metric terms, which are amplified by the high-order derivative operator, and not by the boundary treatment.
We obtain the same values with slip walls, and with the exact metric terms of the Cartesian mesh all errors are below $10^{-13}$.
Thus, the novel boundary fluxes preserve the lake at rest in the presence of a non-constant bottom along open boundaries.

\paragraph{Long time stability}
As in~\cite{winters2026numerical}, we impose the subcritical outflow flux \eqref{eq:subcrit-outflow} on all four boundaries.
The rotating flow and the radiated waves lead to weak, locally incoming flow, $v_n \geq -0.054$ compared to $c \approx 1$, where strictly speaking the inflow flux \eqref{eq:subcrit-inflow} applies.
Switching pointwise between the two fluxes according to the sign of $v_n$, see Remark~\ref{rem:switch}, is also stable and changes the domain averaged total energy by less than $3\cdot 10^{-5}$.
Therefore, we only show results for the outflow flux.

\begin{figure}[!ht]
   \centering
   \includegraphics[width=0.7\textwidth]{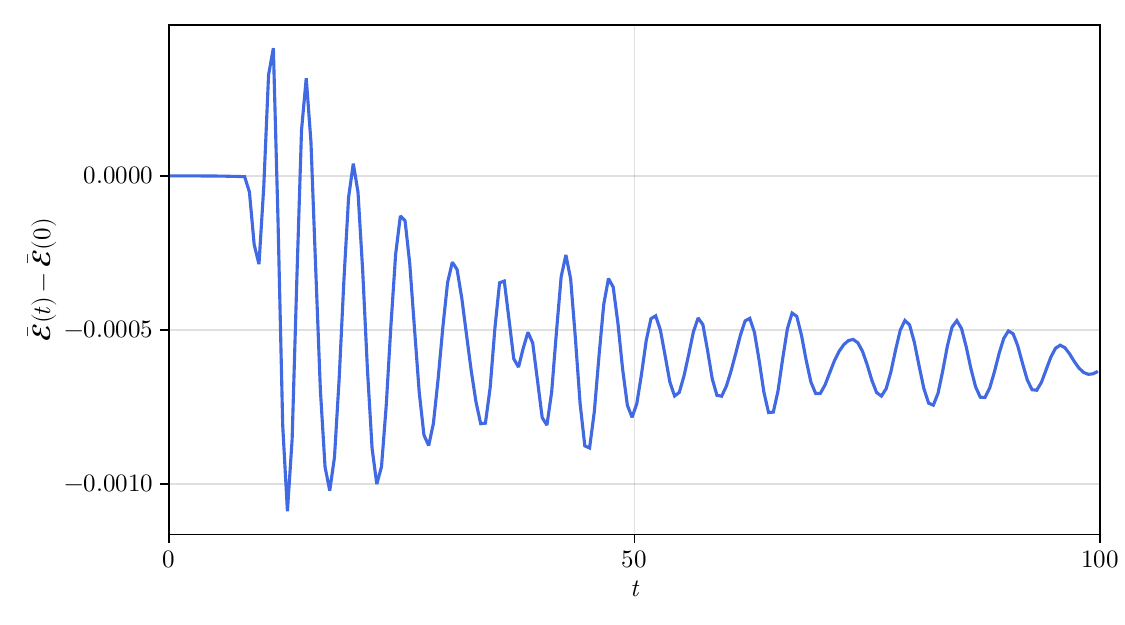}
   \caption{Geostrophic adjustment over the sloping bottom \eqref{eq:geo_bottom}: evolution of the domain averaged total energy $\bar{\energy}$ relative to its initial value.}
   \label{fig:geo_bottom_energy}
\end{figure}

Figure~\ref{fig:geo_bottom_energy} shows the evolution of the domain averaged total energy $\bar{\energy}$, i.e., the integral of \eqref{eq:ent_func} divided by the area of $\Omega$.
The energy remains constant until the radiated gravity waves reach the open boundaries at $t \approx 8.5$.
Afterwards, it oscillates as the waves exit and decreases overall.
The temporary increases are permitted by the bound \eqref{eq:generic_bound3}, since $\Gvec^T\Gvec \neq 0$ even for lake-at-rest data.

\begin{figure}[!ht]
   \centering
    \subfloat[$t=25$]
    {
        \includegraphics[width=0.4\textwidth]{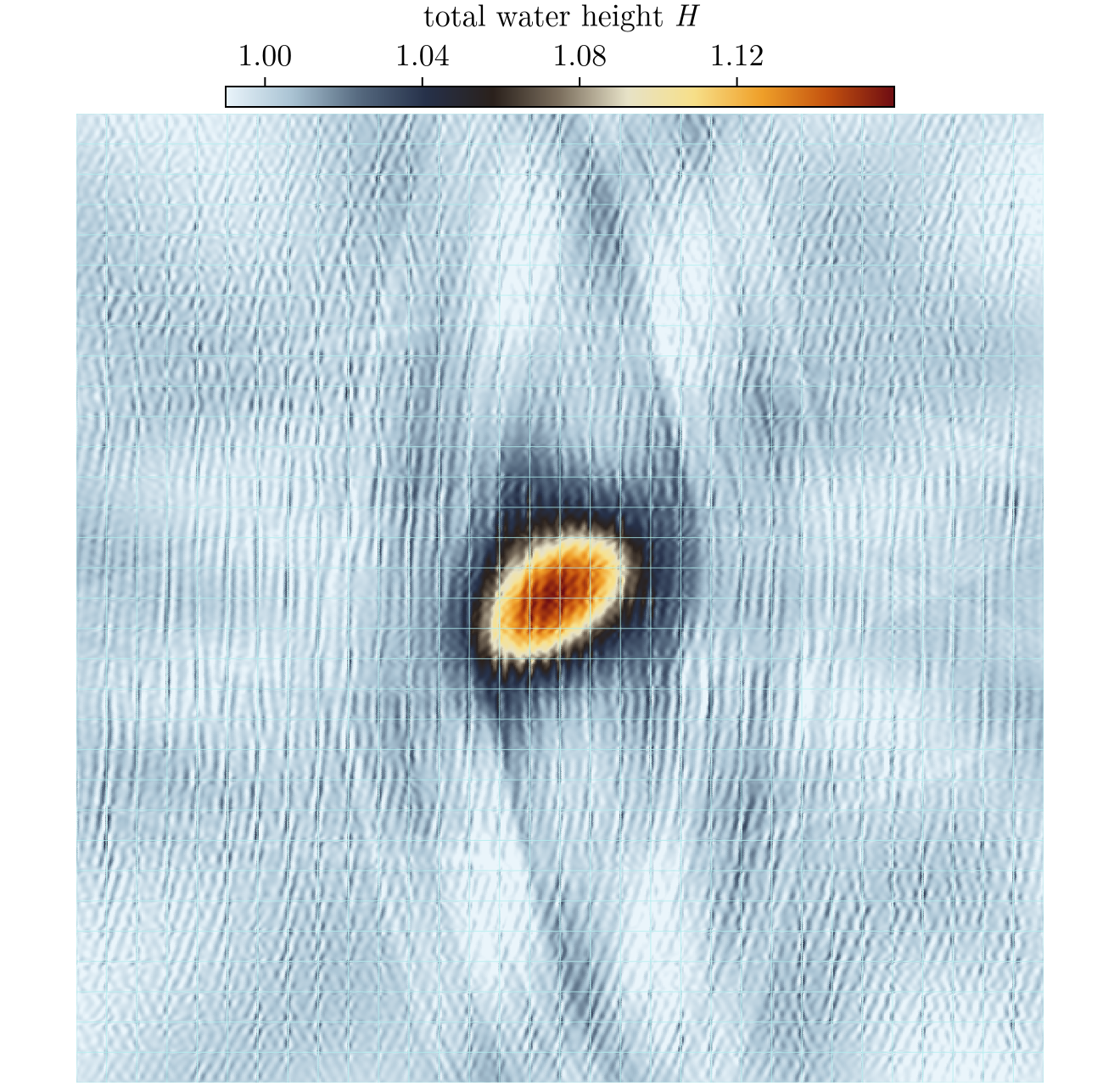}
    }
    \hspace*{0.5cm}
    \subfloat[$t=50$]
    {
        \includegraphics[width=0.4\textwidth]{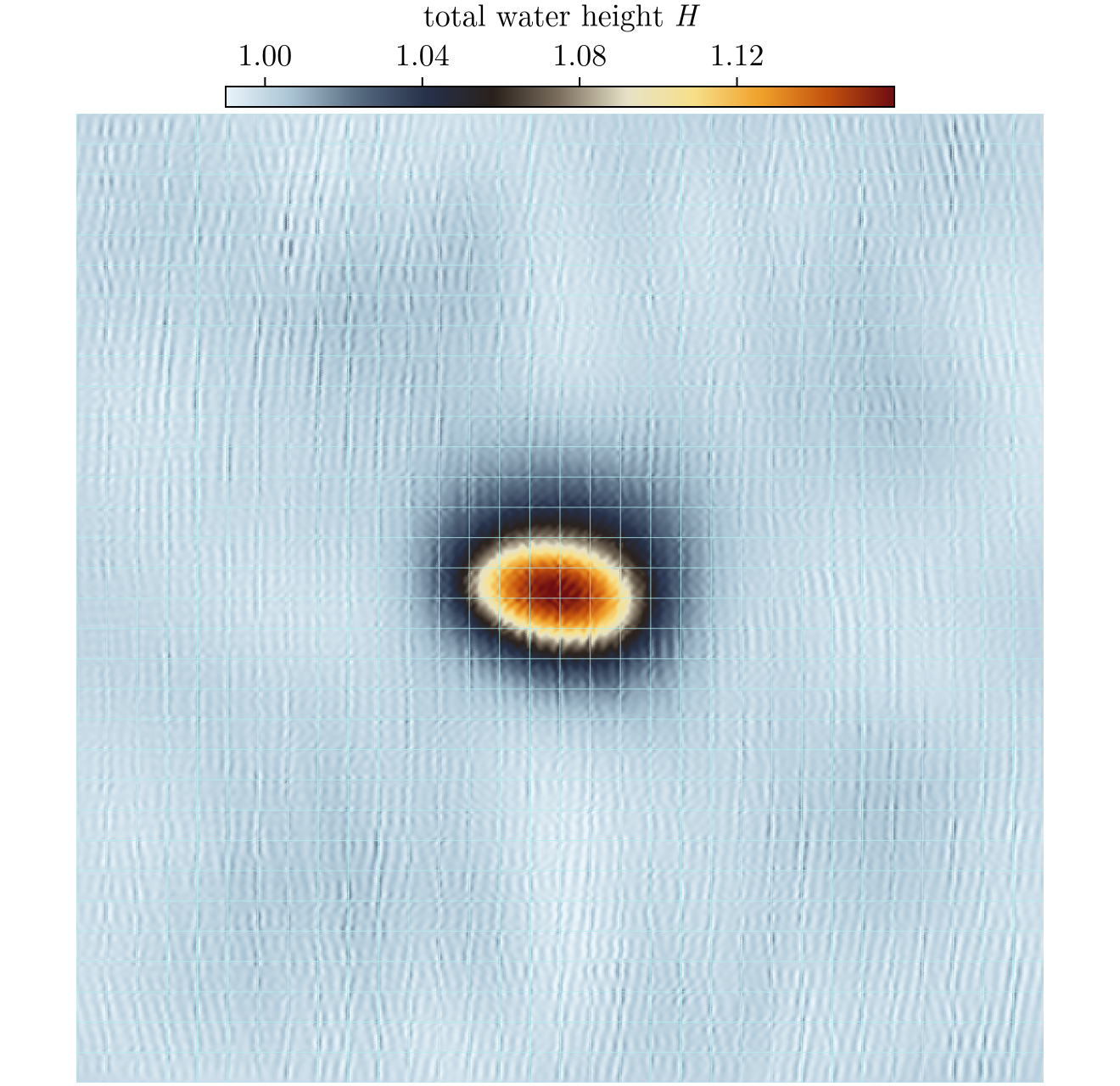}
    }
    \\
    \subfloat[$t=75$]
    {
        \includegraphics[width=0.4\textwidth]{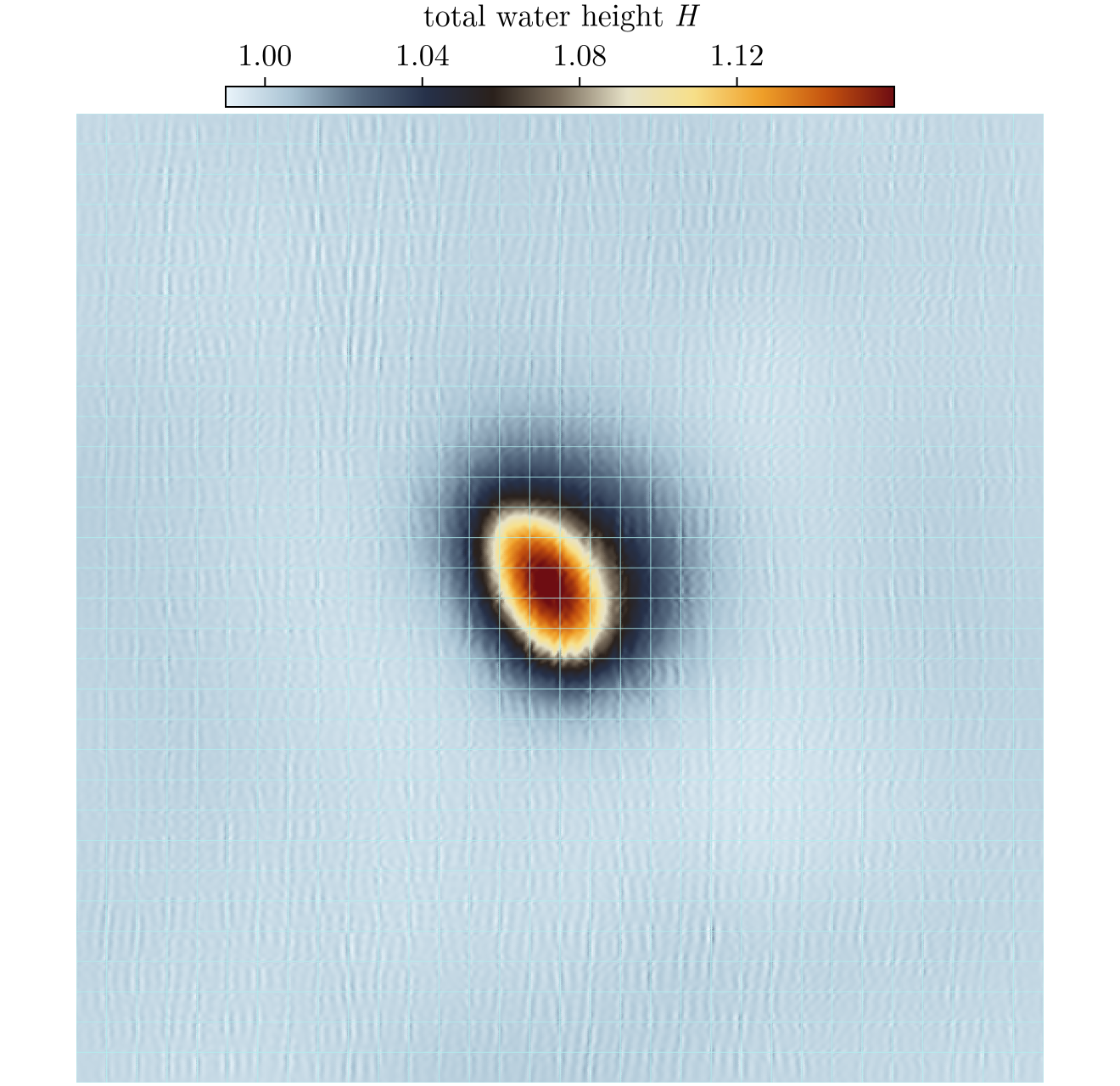}
    }
    \hspace*{0.5cm}
    \subfloat[$t=100$]
    {
        \includegraphics[width=0.4\textwidth]{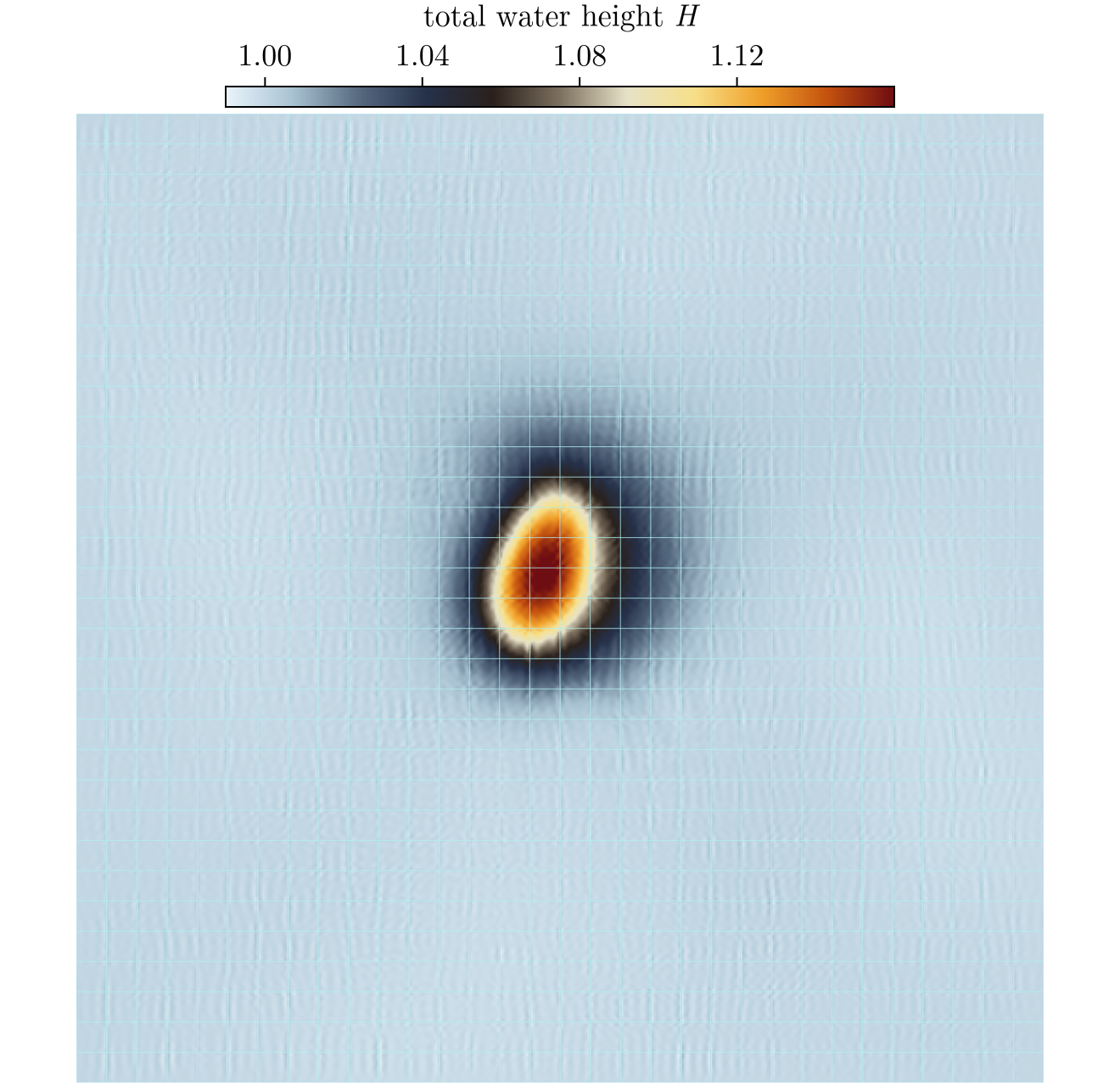}
    }
    \caption{Total water height $H$ of the geostrophic adjustment over the sloping bottom \eqref{eq:geo_bottom} with the novel subcritical outflow flux \eqref{eq:subcrit-outflow} on all boundaries.}
    \label{fig:geo-novel}
\end{figure}

The total water height computed with the novel outflow flux on all boundaries is shown in Figure~\ref{fig:geo-novel} at four times.
The adjusted elliptical vortex remains intact and rotates clockwise while the gravity waves leave the domain.
The fine-scale oscillations in the background stem from the steep initial profile ($R_E = 0.1$) and the absence of interior dissipation.

\paragraph{Artificial reflections}
To quantify the artificial reflections at the open boundaries, we compute a reference solution on the larger domain $[-40,40]^2$ with a $128\times 128$ mesh, i.e., the same element size, the same polynomial degree, and the bottom \eqref{eq:geo_bottom} extended linearly.
Inside $[-10,10]^2$ the two meshes coincide, so that the solutions can be compared node by node without interpolation.
We compare at the element-interior nodes.
For this comparison all runs use the same fixed time step $\Delta t = 0.01$.
Waves reflected at the outer boundary of the reference domain return to $[-10,10]^2$ at about $t\approx 55$, so the reference is reliable up to this time.
As a measure for a fully reflecting boundary we also run the problem with slip walls on all four boundaries.
Further, we consider a standard treatment of the subcritical outflow, where the water height comes from the external data and the velocity from the internal solution~\cite{song2011robust,hou2013robust}, combined with the HLL flux.

\begin{figure}[!ht]
   \centering
   \includegraphics[width=0.75\textwidth]{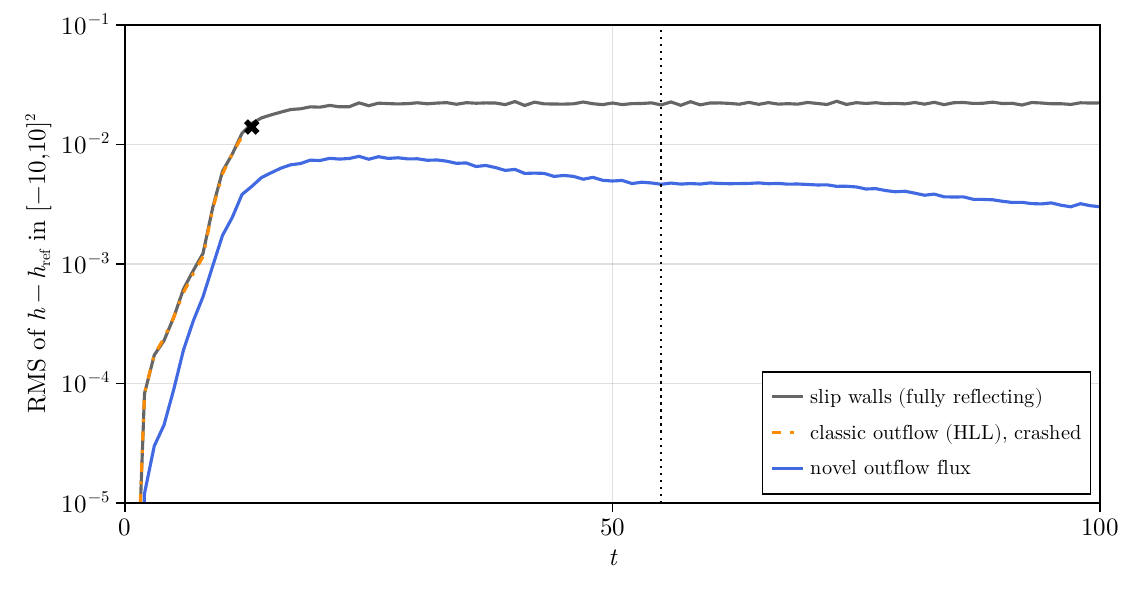}
   \caption{Geostrophic adjustment over the sloping bottom: root mean square difference to the reference solution computed on $[-40,40]^2$, evaluated in $[-10,10]^2$. The dotted line marks $t \approx 55$, after which waves reflected at the outer boundary of the reference domain return to $[-10,10]^2$. The cross marks the crash of the standard HLL outflow treatment.}
   \label{fig:geo-reflection}
\end{figure}

\begin{figure}[!ht]
   \centering
    \subfloat[{Reference on $[-40,40]^2$}]
    {
        \includegraphics[width=0.31\textwidth]{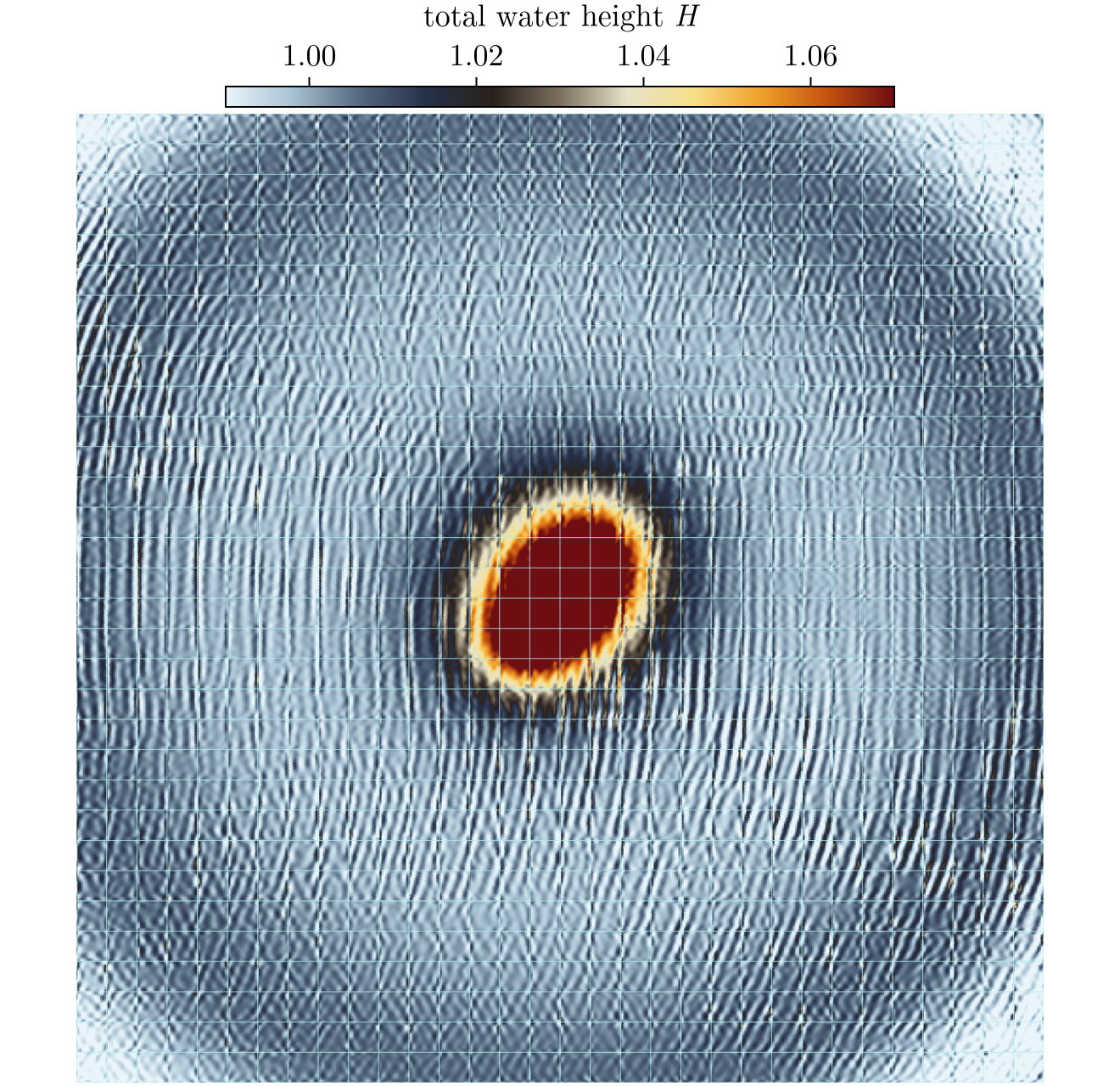}
    }
    \subfloat[Novel outflow flux]
    {
        \includegraphics[width=0.31\textwidth]{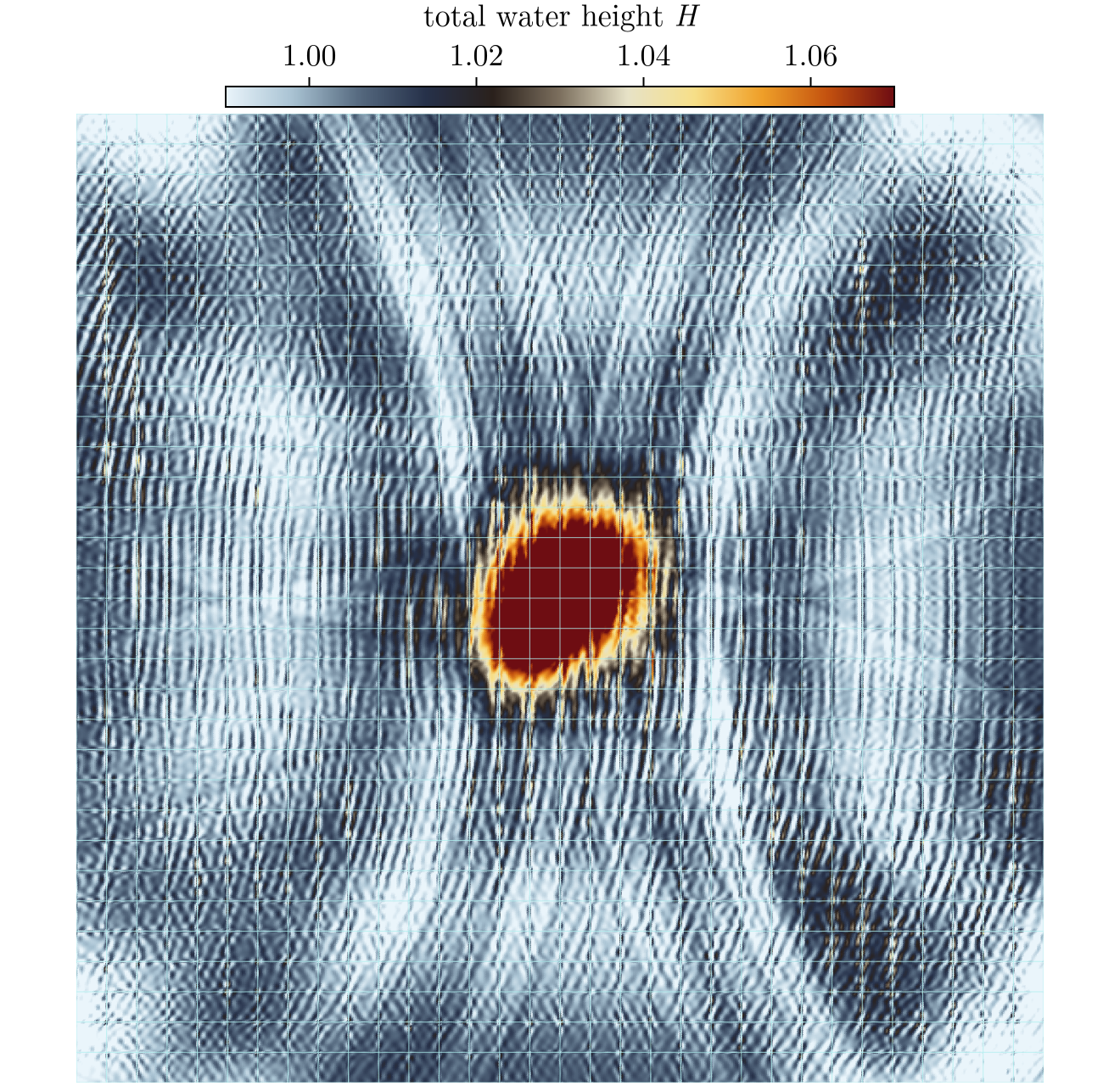}
    }
    \subfloat[Slip walls]
    {
        \includegraphics[width=0.31\textwidth]{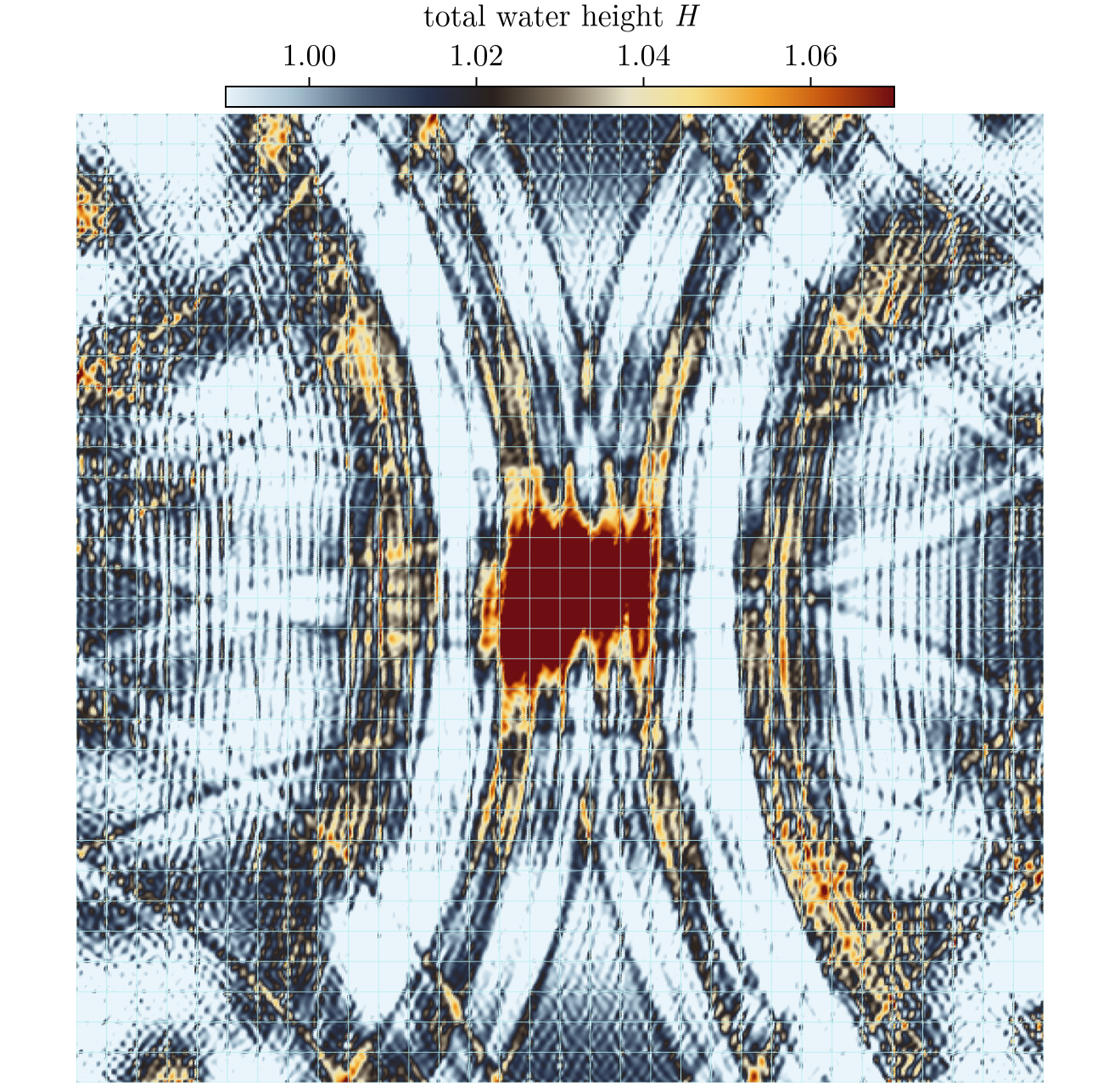}
    }
    \caption{Total water height at $t = 20$ in $[-10,10]^2$ in a narrow color range to highlight the radiated and reflected gravity waves.}
    \label{fig:geo-cmp}
\end{figure}

Figure~\ref{fig:geo-reflection} shows the root mean square (RMS) difference $h - h_{\text{ref}}$ in $[-10,10]^2$ over time.
The standard HLL outflow treatment produces reflections of the same size as the slip walls and crashes between $t = 13$ and $t = 14$, shortly after the gravity waves reach the boundaries.
The novel boundary flux reduces the difference to the reference solution by a factor of roughly three to five compared to the slip walls once the waves have reached the boundaries, e.g., $7.4\cdot 10^{-3}$ versus $2.1\cdot 10^{-2}$ at $t=20$ and $4.7\cdot 10^{-3}$ versus $2.1\cdot 10^{-2}$ at $t=55$.
Figure~\ref{fig:geo-cmp} compares the total water height at $t=20$.
The reflected wave fronts are clearly visible for the slip walls.
The novel boundary flux is not perfectly transparent and reflected fronts remain visible in the color range chosen in Figure~\ref{fig:geo-cmp}.
This is expected, since the boundary flux weakly imposes the incoming nonlinear characteristic variable from the lake-at-rest data rather than an exact non-reflecting condition.

\subsection{Wetting and drying at an open boundary}\label{sec:island}

Open boundaries of coastal and flood models often end on land, so that a part of the boundary is dry and the shoreline moves along it with the flow.
This is demanding for a boundary treatment, because the water height becomes arbitrarily small, the internal and external states can be in different flow regimes, and a node can change between wet and dry in a single time step.
As a final test of robustness we consider such a flow with a moving shoreline that crosses an open boundary.
For this we use a circular dam break over two conical islands, one placed at the center of the domain and the other island split by an open boundary.
The domain is $[-1,1]^2$, the gravitational constant is $g = 9.81$, and the bottom topography
\begin{equation}
    \label{eq:island_bottom}
    b(x,y) = \max\left(0.1,\; 1 - 4\sqrt{x^2+y^2},\; 1 - 2\sqrt{(x-1)^2+y^2}\right)
\end{equation}
consists of an island in the center and a second island that is split by the open boundary $x = 1$.
Initially the fluid is at rest with the total water height
\begin{equation}
    \label{eq:island_ic}
    H(x,y,0) = \max\left(b,\; 0.4 + \frac{1}{1+\exp\left(25\left(\sqrt{x^2+y^2} - 0.3\right)\right)}\right),
\end{equation}
where a water height of approximately $10^{-13}$ is retained in dry areas.
The water column collapses, runs up on both islands, and radiates waves that must leave through the open boundaries.
The external data is the undisturbed state $H = \max(b, 0.4)$ and $\spacevec{v} = 0$, which is dry on the island near the right boundary.
Thus, the internal and the external state at a boundary node may each be wet or dry.

We use polynomial degree $N=4$ on a uniform Cartesian mesh of $32\times 32$ elements.
Wetting and drying in the interior requires additional dissipation and limiting.
We use the HLL flux with the hydrostatic reconstruction of Chen and Noelle~\cite{chen2017new} at the element interfaces, the subcell shock capturing of~\cite{hennemann2021provably}, and a positivity-preserving limiter with a velocity desingularization~\cite{chertock2015well} after each stage of a four-stage, third-order strong stability preserving Runge-Kutta method~\cite{kraaijevanger1991contractivity} with adaptive time steps.
At the boundaries we apply the novel fluxes in the matrix form \eqref{eq:compact_flux} and select the flow regime pointwise from the internal state.
The reference solution is computed on $[-4,4]^2$ with the same element size and contains the complete second island.

The simulation with the novel boundary fluxes runs stably to the final time $t = 3$.
All four flow regimes and dry nodes occur at the boundary during the simulation.
The boundary contribution satisfied $F_n^{\ent} + \Vvec^T(\statevec{F}^*_n - \statevec{F}_n) \geq -\Gvec^T\Gvec$ in every evaluation of the boundary flux, as predicted by the theory.
The same observations hold if the open boundary that splits the island is curved, which we verified with the right boundary $x = 1 + 0.1\sin(2\pi y)$ and curved elements.

\begin{figure}[!ht]
   \centering
   \includegraphics[width=0.9\textwidth]{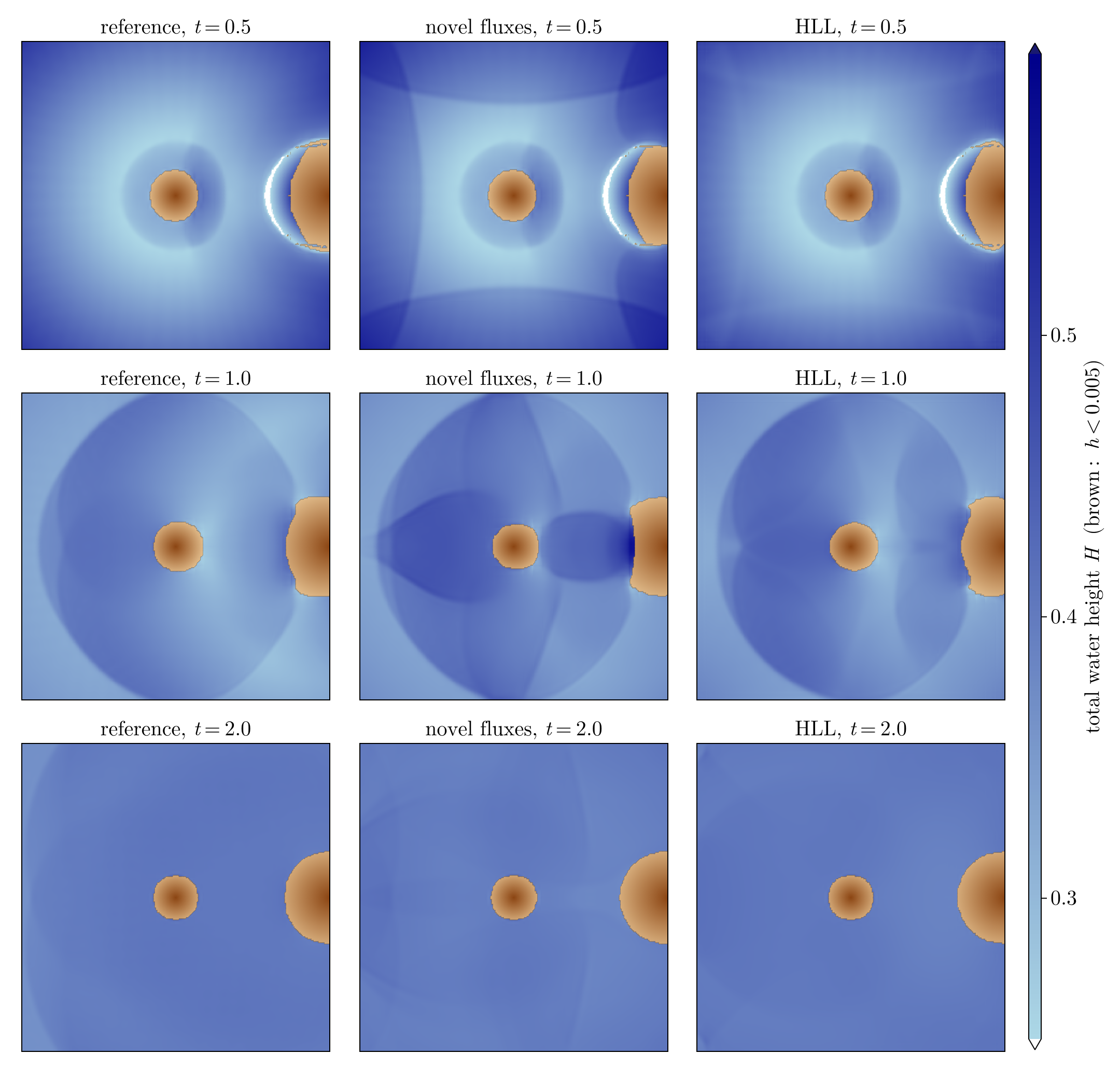}
   \caption{Total water height for the wetting and drying test in $[-1,1]^2$. Left: reference solution on $[-4,4]^2$. Center: novel boundary fluxes. Right: external state imposed with the HLL flux. Brown areas are dry ($h < 0.005$).}
   \label{fig:island}
\end{figure}

\begin{figure}[!ht]
   \centering
   \includegraphics[width=0.75\textwidth]{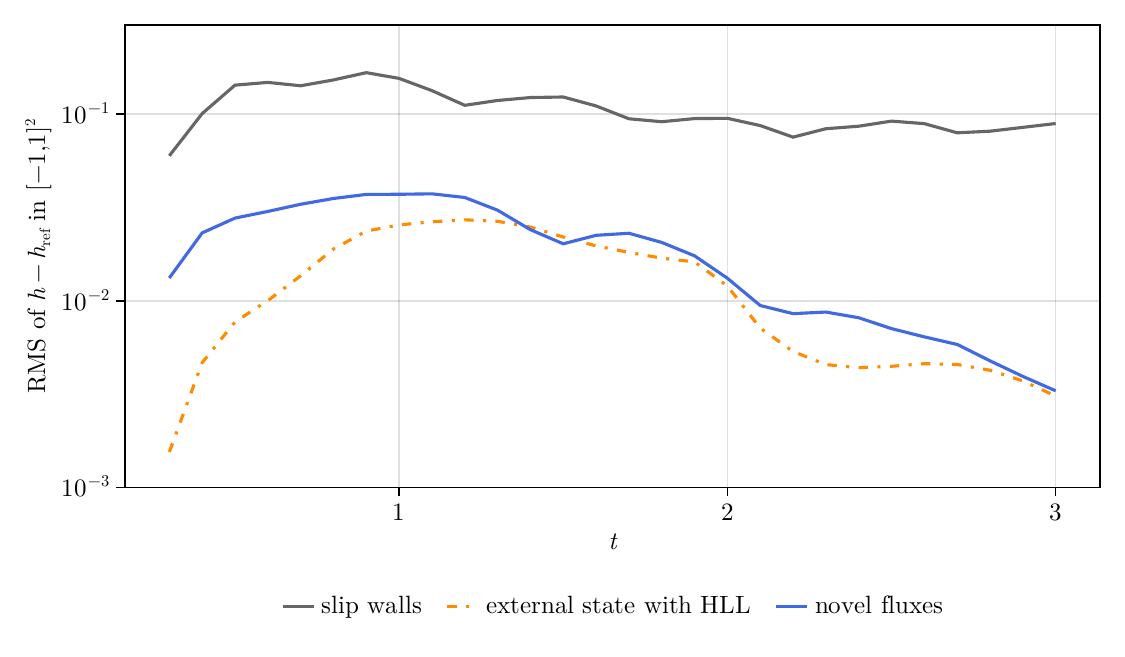}
   \caption{Wetting and drying test: root mean square (RMS) difference to the reference solution computed on $[-4,4]^2$, evaluated in $[-1,1]^2$.}
   \label{fig:island_error}
\end{figure}

For comparison we impose the complete external state through the HLL flux with hydrostatic reconstruction, and we use slip walls as a fully reflecting boundary.
The results are shown in Figures~\ref{fig:island} and~\ref{fig:island_error}.
All treatments are stable in this test, where the interior scheme is dissipative.
The novel fluxes reduce the difference to the reference solution compared to the slip walls, e.g., from $1.4\cdot 10^{-1}$ to $2.8\cdot 10^{-2}$ at $t = 0.5$ and from $8.9\cdot 10^{-2}$ to $3.3\cdot 10^{-3}$ at $t = 3$.
However, they reflect more of the first strong wave than the HLL treatment, for which the difference at $t = 0.5$ is $7.7\cdot 10^{-3}$.
From $t \approx 1.5$ on, the differences of the two treatments are within a factor of two of each other.
Hence, the present boundary fluxes are only partially transparent, as already observed in Section~\ref{sec:geo-bottom}.

\paragraph{Reference level}
In coastal applications heights are commonly measured from the mean sea level, so that the bathymetry is negative.
To mimic this, we repeat the simulation with all heights measured from the still water level, i.e., $b$ and $H$ are shifted by $-0.4$ such that $b < 0$ in the wet part of the domain.
Without a correction the simulation stops between $t = 0.4$ and $t = 0.5$ because $\alpha$ becomes complex at a boundary node.
There, the water height is $h \approx 0.196$ over the bottom $b = -0.3$, i.e., $H \approx -0.104 < b/3 = -0.1$.
This is a physically meaningful state in the trough behind the first wave.
With $b_{\mathrm{ref}} = -0.3$ in the boundary fluxes, see Section~\ref{sec:datum}, the simulation reaches the final time and is as accurate as before.
The shift is applied only inside the boundary flux, so that neither the bathymetry data nor the interior scheme needs to be changed.

\section{Concluding remarks}

We extended the construction of nonlinearly stable numerical boundary flux functions from~\cite{winters2026numerical} to the two-dimensional shallow water equations with a non-constant bottom topography.
The nonlinear energy analysis produced a one-parameter family of boundary matrices whose quadratic forms all reproduce the entropy flux in the normal direction.
Requiring congruence to the diagonal matrix of the flux Jacobian eigenvalues fixed the free parameter and defined a set of nonlinear characteristic variables.
In contrast to the case when $b\equiv 0$, the scaling $\alpha$ of these characteristic variables is solution dependent through the local ratio $b/h$.
Since the diagonal matrix of eigenvalues is independent of the bottom, the number of boundary conditions switches with the normal Froude number exactly as in the linear analysis.
From this decomposition we derived consistent boundary flux functions for all four flow regimes at open boundaries.
In practice, all boundary fluxes, including those for $b \equiv 0$, can be implemented as a single function.

For a manufactured solution in a channel with curved open boundaries over a variable bottom, the novel boundary fluxes remained stable in the subcritical regime, whereas the standard weak imposition of the linearized boundary conditions with LLF or HLL crashed at the curved inflow boundary, unless the HLL flux was also used at all interior interfaces.
In the supercritical regime all boundary treatments behaved alike.
In a geostrophic adjustment test over a sloping bottom, the novel boundary fluxes preserved the lake at rest, remained stable over long times, and reduced the artificial reflections by a factor of roughly three to five compared to reflecting walls, whereas a standard outflow treatment was as reflective as a wall and crashed.
The boundary fluxes also remained stable when a moving shoreline crossed an open boundary, although in this test they reflected the first strong wave more than imposing the external state with an HLL flux.

The numerical results illustrate the difference between a boundary treatment that might work and one that is known to work.
Imposing the complete external state through an HLL flux was stable and less reflective in the wetting and drying test, but the standard weak imposition of the linearized boundary conditions with an HLL flux crashed in the channel with an entropy conservative interior and in the geostrophic adjustment.
With an admissible reference level for the bottom, the novel boundary fluxes ran stably in all tests, as expected from the entropy bound that holds in every flow regime.
However, the present boundary fluxes are only partially transparent.

With the entropy bound \eqref{eq:generic_bound3} in place as a baseline, additional features can be built on top of it in a systematic way.
A natural next step is to reduce the remaining artificial reflections making the open boundaries more ``transparent'' while retaining the bound.
Future work also includes the treatment of a bottom topography that is discontinuous across the physical boundary and the extension of the strategy to multi-layer shallow water models~\cite{ersing2024entropy}.

\section*{CRediT authorship contribution statement}

	{\bf Andrew R. Winters:} Conceptualization; Formal analysis; Methodology; Investigation; Visualization; Software; Writing - original draft

\section*{Data Availability}

	A reproducibility repository with necessary instructions and code to reproduce the presented results is available on Zenodo and GitHub~\cite{winters2026bottomRepro}.

\section*{Declaration of generative AI use}

Claude Opus 5.6 was used to assist in the preparation of this work.
The author reviewed and edited the content as needed and takes full responsibility.

\section*{Declaration of competing interest}

	The author declares that they have no known competing financial interests or personal relationships that could have appeared to influence the work reported in this paper.

\appendix

\section{Details of the nonlinear energy analysis}\label{app:energy}

Herein, we collect the technicalities and manipulations to find the symmetric boundary matrix and congruence scaling of the shallow water
equations including a bottom topography.

\subsection{The extra term in the energy equation}\label{app:extra_term}

We compute the matrix in the last term of \eqref{eq:energy_raw}.
As $b_t = 0$ we have $H_t = h_t$, and from \eqref{eq:symmetrizer} and \eqref{eq:PA}
\begin{equation}
    \begin{gathered}
    \PMat_t = \frac{1}{2}
    \begin{pmatrix}
        0 & 0 & 0\\[0.05cm]
        0 & h_t & 0\\[0.05cm]
        0 & 0 & h_t
    \end{pmatrix},
    \quad
    (\PMat\,\AxMat)_x = \frac{1}{2}
    \begin{pmatrix}
        g (v_1)_x & g h_x & 0\\[0.05cm]
        g h_x & (h v_1)_x & 0\\[0.05cm]
        0 & 0 & (h v_1)_x
    \end{pmatrix},
    \\[0.2cm]
    (\PMat\,\AyMat)_y = \frac{1}{2}
    \begin{pmatrix}
        g (v_2)_y & 0 & g h_y\\[0.05cm]
        0 & (h v_2)_y & 0\\[0.05cm]
        g h_y & 0 & (h v_2)_y
    \end{pmatrix}.
    \end{gathered}
\end{equation}
The second and third diagonal entries of the sum vanish by the continuity equation $h_t + (h v_1)_x + (h v_2)_y = 0$, so that
\begin{equation}
    \PMat_t + (\PMat\,\AxMat)_x + (\PMat\,\AyMat)_y
    =
    \frac{g}{2}
    \begin{pmatrix}
        (v_1)_x + (v_2)_y & h_x & h_y\\[0.05cm]
        h_x & 0 & 0\\[0.05cm]
        h_y & 0 & 0
    \end{pmatrix}.
\end{equation}
Together with
\begin{equation}
    2\PMat\,\CMat =
    \begin{pmatrix}
        0 & -g b_x & -g b_y\\[0.05cm]
        0 & 0 & 0\\[0.05cm]
        0 & 0 & 0
    \end{pmatrix},
\end{equation}
and $-g b_x - \frac{g}{2}h_x = -\frac{g}{2}(H_x + b_x)$, $\frac{g}{2}h_x = \frac{g}{2}(H_x - b_x)$, we find
\begin{equation}
    2\PMat\,\CMat - \PMat_t - (\PMat\,\AxMat)_x - (\PMat\,\AyMat)_y
    =
    -\frac{g}{2}
    \begin{pmatrix}
        (v_1)_x + (v_2)_y & H_x + b_x & H_y + b_y\\[0.05cm]
        H_x - b_x & 0 & 0\\[0.05cm]
        H_y - b_y & 0 & 0
    \end{pmatrix}.
\end{equation}
Contracting from both sides with $\zvec = (H, v_1, v_2)^T$ the bottom gradients cancel and
\begin{equation}
    \begin{aligned}
    \zvec^T\left(2\PMat\,\CMat - \PMat_t - (\PMat\,\AxMat)_x - (\PMat\,\AyMat)_y\right)\zvec
    &= -\frac{g}{2}H^2 (v_1)_x - g v_1 H H_x - \frac{g}{2}H^2 (v_2)_y - g v_2 H H_y\\[0.1cm]
    &= -\frac{g}{2}\left(H^2 v_1\right)_x - \frac{g}{2}\left(H^2 v_2\right)_y,
    \end{aligned}
\end{equation}
which is \eqref{eq:extra_term}.
Further, from \eqref{eq:PA}
\begin{equation}
    \zvec^T\PMat\,\AxMat\zvec = \frac{1}{2}\left(g v_1 H^2 + 2 g h H v_1 + h v_1(v_1^2 + v_2^2)\right)
    = F^{\ent}_1 + \frac{g}{2}H^2 v_1,
\end{equation}
and analogously in the $y$-direction, which is \eqref{eq:flux_quadratic}.

\subsection{The correction matrices}\label{app:correction}

We construct $\KxMat$ such that \eqref{eq:K_condition} holds and $\PMat\,\KxMat$ is symmetric.
As the term $\frac{g}{2}H^2 v_1$ only couples $H$ and $v_1$, we take the ansatz
\begin{equation}
    \KxMat =
    \begin{pmatrix}
        a_1 & a_2 & 0\\[0.05cm]
        a_3 & a_4 & 0\\[0.05cm]
        0 & 0 & 0
    \end{pmatrix}.
\end{equation}
Symmetry of $\PMat\,\KxMat$ requires $a_1 = a_4$ and $a_3 = g a_2/(H - b) = g a_2 / h$, so that
\begin{equation}
    \PMat\,\KxMat =
    \frac{1}{2}
    \begin{pmatrix}
        g a_1 & g a_2 & 0\\[0.05cm]
        g a_2 & a_1 h & 0\\[0.05cm]
        0 & 0 & 0
    \end{pmatrix}
    \quad\text{and}\quad
    \zvec^T\PMat\,\KxMat\zvec = g H v_1 a_2 + \frac{a_1}{2}\left(g H^2 + h v_1^2\right).
\end{equation}
The simplest choice that satisfies \eqref{eq:K_condition} is $a_1 = 0$ and $a_2 = H/2$, which gives $\KxMat$ in \eqref{eq:K_mats} and $\PMat\,\KxMat = \frac{gH}{4}(\hat{e}_1\hat{e}_2^T + \hat{e}_2\hat{e}_1^T)$.
The matrix $\KyMat$ follows analogously.

\subsection{The boundary matrix}\label{app:bndy_matrix}

The last two diagonal entries of the scaling matrix $\SMat$ in \eqref{eq:rotation} are equal, so that $\SMat$ commutes with the rotation matrix $\NMat$.
Hence, the variables \eqref{eq:rotatedPrimVars} are $\Uvec = \SMat\,\NMat\,\zvec = \NMat\,\SMat\,\zvec$.
With $\PMat = \SMat^2$ and $\NMat^T\,\NMat = \IMat$ we can write
\begin{equation}
    \PMat(\AxMat - \KxMat)n_1 + \PMat(\AyMat - \KyMat)n_2
    =
    \SMat\,\NMat^T\,
    \underbrace{\left[\NMat\,\SMat\left((\AxMat - \KxMat)n_1 + (\AyMat - \KyMat)n_2\right)\invSMat\,\NMat^T\right]}_{\eqqcolon\,\BMat}\,
    \NMat\,\SMat,
\end{equation}
which gives the quadratic form \eqref{eq:bndy_quadratic}.
It remains to compute the matrix in the brackets.
From \eqref{eq:quasi_linear_mats} and \eqref{eq:K_mats}, with $H - b - H/2 = H/2 - b$, we have
\begin{equation}
    (\AxMat - \KxMat)n_1 + (\AyMat - \KyMat)n_2
    =
    \begin{pmatrix}
        v_n & \left(\frac{H}{2} - b\right)n_1 & \left(\frac{H}{2} - b\right)n_2\\[0.1cm]
        g\left(1 - \frac{H}{2h}\right)n_1 & v_n & 0\\[0.1cm]
        g\left(1 - \frac{H}{2h}\right)n_2 & 0 & v_n
    \end{pmatrix}.
\end{equation}
Substituting $H = h + b$ gives $\frac{H}{2} - b = \frac{h - b}{2}$ and $g(1 - \frac{H}{2h}) = \frac{g(h - b)}{2h}$.
The similarity transformation with $\SMat$ symmetrizes the matrix
\begin{equation}
    \SMat\left((\AxMat - \KxMat)n_1 + (\AyMat - \KyMat)n_2\right)\invSMat
    =
    \begin{pmatrix}
        v_n & \frac{\sqrt{g}(h - b)}{2\sqrt{h}}n_1 & \frac{\sqrt{g}(h - b)}{2\sqrt{h}}n_2\\[0.1cm]
        \frac{\sqrt{g}(h - b)}{2\sqrt{h}}n_1 & v_n & 0\\[0.1cm]
        \frac{\sqrt{g}(h - b)}{2\sqrt{h}}n_2 & 0 & v_n
    \end{pmatrix},
\end{equation}
and the rotation with $\NMat$ and $n_1^2 + n_2^2 = 1$ yields
\begin{equation}
    \BMat
    =
    \begin{pmatrix}
        v_n & \frac{\sqrt{g}(h - b)}{2\sqrt{h}} & 0\\[0.1cm]
        \frac{\sqrt{g}(h - b)}{2\sqrt{h}} & v_n & 0\\[0.1cm]
        0 & 0 & v_n
    \end{pmatrix}
    =
    \begin{pmatrix}
        v_n & \frac{c}{2}\left(1 - \frac{b}{h}\right) & 0\\[0.1cm]
        \frac{c}{2}\left(1 - \frac{b}{h}\right) & v_n & 0\\[0.1cm]
        0 & 0 & v_n
    \end{pmatrix},
\end{equation}
which is \eqref{eq:B_mat}.

\section{Numerical flux derivations}\label{app:fluxes}

To create the boundary flux functions given in Sections~\ref{sec:subcrit-outflow}--\ref{sec:supercrit-inflow} we restate the expression we wish to mimic
\begin{equation}
\begin{aligned}
   \label{app:commonCondition}
   \statevec{F}^*_n - \statevec{F}_n &= 2\,\invMMatT\,\NMat^T\,\SMat\,\TMat\,\IMinus\,\sqrtLambM\left(\sqrtLambM\Wminus - \Gvec\right)\\
   &= 2\,\invMMatT\,\NMat^T\,\SMat\,\TMat\,\IMinus\,\absLambM\Wminus - 2\,\invMMatT\,\NMat^T\,\SMat\,\TMat\,\IMinus\,\sqrtLambM\Gvec
   \\
   &= \text{\textcircled{1}} - \text{\textcircled{2}}.
\end{aligned}
\end{equation}
As in~\cite{winters2026numerical}, we first expand the internal term \textcircled{1} to identify the physical flux $\statevec{F}_n$ and the remaining internal contributions of the boundary flux.
Then, we incorporate the boundary data in \textcircled{2}.
The resulting expression is simplified with the following set of identities
\begin{align}
    \frac{\alpha^2}{2}H &= h\left(1 - \alpha\right), \label{app:id_alpha}\\[0.1cm]
    \cext^2 + g b &= g\Hext, \qquad c^2 + g b = g H, \label{app:id_H}\\[0.1cm]
    c\,\cext &= g\sqrt{h\hext} = g\geo{h}, \label{app:id_geo}\\[0.1cm]
    v_1 = n_1 v_n - n_2 v_\tau, &\qquad v_2 = n_2 v_n + n_1 v_\tau, \label{app:id_rot}
\end{align}
where \eqref{app:id_alpha} is the identity \eqref{eq:alpha_identity} for the internal scaling $\alpha$.
In particular, identity \eqref{app:id_alpha} gives for the pressure-like terms
\begin{equation}
    \label{app:id_alpha_ext}
    \frac{\alpha^2}{2}\,\frac{g h H}{2} = (1 - \alpha)\frac{g h^2}{2}.
\end{equation}
We apply \eqref{app:id_alpha} only to terms that contain the internal total water height $H$.
In the boundary data terms, which contain $\Hext$, the factor $\alpha^2$ is kept, because replacing it would introduce the ratio $\Hext/H$ and thus a division by zero for $H = 0$.
Throughout, we abbreviate the combinations of external quantities
\begin{equation}
    \label{app:mp}
    m_{\ext} = \alpha g \Hext - \cext\vnext
    \quad\text{and}\quad
    p_{\ext} = \alpha g \Hext + \cext\vnext.
\end{equation}

\subsection[Derivation of subcritical outflow boundary flux]{Derivation of subcritical outflow boundary flux \eqref{eq:subcrit-outflow}}\label{app:subcrit-outflow}

For the subcritical outflow regime we have $v_n > 0$ and $v_n < c$ with $c = \sqrt{gh}$.
From the eigenvalue matrix $\LambMat = \text{diag}(v_n - c,\,v_n,\,v_n + c)$ there is one negative term so that
\begin{equation}
    \IMinus = \text{diag}(1,\,0,\,0)
    \quad\text{and}\quad
    \absLambM = \text{diag}(|v_n - c|,\,0,\,0) = \text{diag}(c - v_n,\,0,\,0).
\end{equation}
The penalty variable at the boundary is
\begin{equation}
    \Wminus = \frac{1}{2\sqrt{g}}\begin{pmatrix}
        \alpha g H - c v_n\\[0.1cm]
        0\\[0.1cm]
        0
    \end{pmatrix},
\end{equation}
where $\alpha$ is the positive root of \eqref{eq:alpha_quadratic} in the form \eqref{eq:alpha_rational}.
We expand the first term in \eqref{app:commonCondition}, collect like terms, and apply the forms of $\IMinus$, $\absLambM$, and $\Wminus$ above to obtain
\begin{equation}
    \label{app:subcritTerm1}
    \text{\textcircled{1}}
    =
    \begin{pmatrix}
        \frac{\alpha}{2} h v_n + (1-\alpha)h c + \frac{\alpha}{2 g}c v_n^2\\\hdashline
        \left(\frac{\alpha}{4} + \frac{1}{2}\right) h v_1 v_n + \frac{1 - \alpha}{2} h c v_1 + \frac{\alpha}{4g} c v_1 v_n^2
         + \frac{\alpha^2}{2}\,\frac{g h^2}{2} n_1 + \frac{h v_n}{2} ((1+\alpha)c - v_n) n_1\\[0.1cm]
         + \frac{\alpha}{2}c\,b\left(\frac{\alpha}{2}c + v_n - c\right) n_1\\\hdashline
        \left(\frac{\alpha}{4} + \frac{1}{2}\right) h v_2 v_n + \frac{1 - \alpha}{2} h c v_2 + \frac{\alpha}{4g} c v_2 v_n^2
         + \frac{\alpha^2}{2}\,\frac{g h^2}{2} n_2 + \frac{h v_n}{2} ((1+\alpha)c - v_n) n_2\\[0.1cm]
         + \frac{\alpha}{2}c\,b\left(\frac{\alpha}{2}c + v_n - c\right) n_2
    \end{pmatrix}
    -
    \statevec{F}_n.
\end{equation}
We have identified the internal flux contributions in the normal direction, $\statevec{F}_n$, as well as remaining contributions to be built into the boundary flux function.
The terms involving the bottom are simplified with $\frac{\alpha}{2}c\,b\,\frac{\alpha}{2}c = \frac{\alpha^2}{2}\frac{g h b}{2}$ and \eqref{app:id_alpha_ext}
\begin{equation}
    \frac{\alpha^2}{2}\,\frac{g h^2}{2} n_1 + \frac{\alpha}{2}c\,b\left(\frac{\alpha}{2}c + v_n - c\right) n_1
    =
    \frac{\alpha^2}{2}\,\frac{g h H}{2} n_1 - \frac{\alpha}{2}c\,b\,(c - v_n) n_1
    =
    (1-\alpha)\frac{g h^2}{2} n_1 - \frac{\alpha}{2}c\,b\,(c - v_n) n_1,
\end{equation}
and analogously for the third component.

Next, we consider the boundary data contribution from \eqref{app:commonCondition}.
For subcritical outflow, the external state satisfies
\begin{equation}
    \absLambMExt = \text{diag}(\cext - \vnext,\, 0,\, 0),
\end{equation}
so that the ansatz \eqref{eq:G_ansatz} gives
\begin{equation}
    \Gvec = \sqrt{\absLambMExt}\WminusExt
    =
    \frac{1}{2\sqrt{g}}\begin{pmatrix}
        \sqrt{\cext - \vnext}\,(\alpha g\Hext - \cext\vnext)\\0\\0
    \end{pmatrix}.
\end{equation}
The products of the internal and external eigenvalues combine into the geometric mean
\begin{equation}
    \sqrt{\absLambM\,\absLambMExt}
    =
    \text{diag}
    \left(
    \sqrt{(c - v_n)(\cext - \vnext)},\,0,\,0
    \right)
    =
    \text{diag}
    \left(
    \geo{\lambda_1},\,0,\,0
    \right).
\end{equation}
With this notation and $m_{\ext}$ from \eqref{app:mp}, the second term from \eqref{app:commonCondition} is
\begin{equation}
    \label{app:subcritTerm2}
    \text{\textcircled{2}}
    =
    \frac{\geo{\lambda_1}}{2g}\, m_{\ext}
    \begin{pmatrix}
        \alpha\\[0.1cm]
        \frac{1}{2}(\alpha v_1 - 2cn_1)\\[0.1cm]
        \frac{1}{2}(\alpha v_2 - 2cn_2)
    \end{pmatrix}.
\end{equation}
For the first component we find
\begin{equation}
    -\frac{\alpha}{2g}\geo{\lambda_1}\left(\alpha g\Hext - \cext\vnext\right)
    =
    -\frac{\alpha^2}{2}\geo{\lambda_1}\Hext + \frac{\alpha}{2g}\geo{\lambda_1}\cext\vnext.
\end{equation}
For the second component we expand the product and use \eqref{app:id_geo}
\begin{equation}
    \begin{aligned}
    -\frac{1}{4g}\geo{\lambda_1}\, m_{\ext}(\alpha v_1 - 2 c n_1)
    &=
    -\frac{\alpha^2}{4}\geo{\lambda_1} v_1\Hext
    + \frac{\alpha}{2}\geo{\lambda_1} c\,\Hext n_1\\[0.1cm]
    &\quad + \frac{\alpha}{4g}\geo{\lambda_1}\cext v_1\vnext
    - \frac{1}{2g}\geo{\lambda_1} c\,\cext\vnext n_1\\[0.1cm]
    &=
    -\frac{\alpha^2}{4}\geo{\lambda_1} v_1\Hext
    + \frac{\alpha}{4g}\geo{\lambda_1}\cext v_1\vnext\\[0.1cm]
    &\quad + \frac{\alpha}{2}\geo{\lambda_1}\, c\,\Hext n_1
    - \frac{1}{2}\geo{\lambda_1}\geo{h}\vnext n_1,
    \end{aligned}
\end{equation}
and analogously for the third component.
Inserting the simplified contributions of \eqref{app:subcritTerm1} and \eqref{app:subcritTerm2} into \eqref{app:commonCondition}, the terms that do not involve $\statevec{F}_n$ define the boundary flux \eqref{eq:subcrit-outflow}.

To verify consistency we set $\Uext = \Uvec$ such that $\geo{\lambda_1} = c - v_n$, $\geo{h} = h$, and $\Hext = H$.
For the first component this gives
\begin{equation}
    \begin{aligned}
    \statevec{F}^*_{n,1}(\Uvec,\Uvec)
    &= \frac{\alpha}{2} h v_n + (1-\alpha)h c + \frac{\alpha}{2 g}c v_n^2
      + (\alpha - 1)(c - v_n)\, h
      + \frac{\alpha}{2g}(c - v_n) c\, v_n\\[0.1cm]
    &= \frac{\alpha}{2} h v_n + (1 - \alpha) h v_n + \frac{\alpha}{2} h v_n = h v_n,
    \end{aligned}
\end{equation}
where we used $c^2 = g h$ and $-\frac{\alpha^2}{2}(c - v_n)H = (\alpha - 1)(c - v_n)h$ from \eqref{app:id_alpha}.
The momentum components follow in the same way with \eqref{app:id_alpha} and \eqref{app:id_rot}.

\subsection[Derivation of subcritical inflow boundary flux]{Derivation of subcritical inflow boundary flux \eqref{eq:subcrit-inflow}}\label{app:subcrit-inflow}

For the subcritical inflow regime we have $v_n < 0$ and $|v_n| < c$.
There are two negative terms in $\LambMat$ so that
\begin{equation}
    \IMinus = \text{diag}(1,\,1,\,0).
\end{equation}
From the definition of the absolute value we have $v_n = -|v_n|$ and $|v_n - c| = |v_n| + c$, so that
\begin{equation}
\absLambM = \text{diag}(|v_n - c|,\,|v_n|,\,0) = \text{diag}(|v_n| + c,\,|v_n|,\,0).
\end{equation}
The penalty variables at the boundary are
\begin{equation}
    \Wminus = \frac{1}{2\sqrt{g}}\begin{pmatrix}
        \alpha g H - c v_n\\[0.1cm]
        \sqrt{2}\, c\, v_\tau\\[0.1cm]
        0
    \end{pmatrix}.
\end{equation}
We expand the first term in \eqref{app:commonCondition}, collect like terms, and use $|v_n| = -v_n$ to obtain
\begin{equation}
    \label{app:subcritInTerm1}
    \text{\textcircled{1}}
    =
    \begin{pmatrix}
        \frac{\alpha}{2} h v_n + (1-\alpha)h c + \frac{\alpha}{2 g}c v_n^2\\\hdashline
        \left(\frac{\alpha}{4} - \frac{1}{2}\right) h v_1 v_n + \frac{1 - \alpha}{2} h c v_1 + \frac{\alpha}{4g} c v_1 v_n^2
         + \frac{\alpha^2}{2}\,\frac{g h^2}{2} n_1 + \frac{h v_n}{2} ((1+\alpha)c + v_n) n_1\\[0.1cm]
         + \frac{\alpha^2}{2}\,\frac{g h b}{2} n_1 - \frac{\alpha}{2}c^2 b\, n_1 + \frac{\alpha}{2} c\, b\, v_n n_1\\\hdashline
        \left(\frac{\alpha}{4} - \frac{1}{2}\right) h v_2 v_n + \frac{1 - \alpha}{2} h c v_2 + \frac{\alpha}{4g} c v_2 v_n^2
         + \frac{\alpha^2}{2}\,\frac{g h^2}{2} n_2 + \frac{h v_n}{2} ((1+\alpha)c + v_n) n_2\\[0.1cm]
         + \frac{\alpha^2}{2}\,\frac{g h b}{2} n_2 - \frac{\alpha}{2}c^2 b\, n_2 + \frac{\alpha}{2} c\, b\, v_n n_2
    \end{pmatrix}
    -
    \statevec{F}_n.
\end{equation}
Combining the terms with $\alpha^2/2$ and applying \eqref{app:id_alpha_ext} the bottom contributions in the second component become
\begin{equation}
    \frac{\alpha^2}{2}\,\frac{g h H}{2} n_1 - \frac{\alpha}{2}c\,b\,(c - v_n) n_1
    =
    (1-\alpha)\frac{g h^2}{2} n_1 - \frac{\alpha}{2}c\,b\,(c - v_n) n_1,
\end{equation}
which is the same form as in the subcritical outflow case.
The analogous result holds for the third component.

For the boundary data, the external state satisfies
\begin{equation}
    \absLambMExt = \text{diag}(|\vnext| + \cext,\, |\vnext|,\, 0),
\end{equation}
so that
\begin{equation}
    \Gvec = \sqrt{\absLambMExt}\WminusExt
    =
    \frac{1}{2\sqrt{g}}
    \begin{pmatrix}
        \sqrt{|\vnext| +\cext}\,(\alpha g\Hext - \cext\vnext)\\[0.1cm]
        \sqrt{2}\sqrt{|\vnext|}\,\cext\vtext\\[0.1cm]
        0
    \end{pmatrix}.
\end{equation}
The geometric means are
\begin{equation}
    \sqrt{\absLambM\,\absLambMExt}
    =
    \text{diag}
    \left(
    \sqrt{(|v_n| + c)(|\vnext| + \cext)},\,\sqrt{|v_n|\,|\vnext|},\,0
    \right)
    =
    \text{diag}
    \left(
    \geo{\lambda_1},\,\geo{\lambda_2},\,0
    \right).
\end{equation}
With this notation and \eqref{app:id_geo}, the second term from \eqref{app:commonCondition} for subcritical inflow is
\begin{equation}
    \label{app:subcritInTerm2}
    \text{\textcircled{2}}
    =
    \frac{\geo{\lambda_1}}{2g}\, m_{\ext}
    \begin{pmatrix}
        \alpha\\[0.1cm]
        \frac{1}{2}(\alpha v_1 - 2cn_1)\\[0.1cm]
        \frac{1}{2}(\alpha v_2 - 2cn_2)
    \end{pmatrix}
    +
    \geo{\lambda_2}\geo{h}\vtext
    \begin{pmatrix}
        0\\[0.1cm]
        -n_2\\[0.1cm]
        n_1
    \end{pmatrix}.
\end{equation}
The first part of \eqref{app:subcritInTerm2} is identical to \eqref{app:subcritTerm2} and simplifies in the same way.
The second part is new and imposes the tangential velocity at the inflow boundary.
Inserting the simplified contributions of \eqref{app:subcritInTerm1} and \eqref{app:subcritInTerm2} into \eqref{app:commonCondition}, the terms that do not involve $\statevec{F}_n$ define the boundary flux \eqref{eq:subcrit-inflow}.

For consistency we set $\Uext = \Uvec$ such that $\geo{\lambda_1} = |v_n| + c = c - v_n$, $\geo{\lambda_2} = |v_n| = -v_n$, $\geo{h} = h$, and $\Hext = H$.
The first component then coincides with the subcritical outflow case and equals $h v_n$.
In the momentum components, the tangential terms $\mp v_n h v_\tau n_{2,1}$ combine with the remaining terms through \eqref{app:id_rot} to recover $\statevec{F}_n$.

\subsection[Derivation of supercritical inflow boundary flux]{Derivation of supercritical inflow boundary flux \eqref{eq:supercrit-inflow}}\label{app:supercrit-inflow}

For supercritical inflow we have $v_n < 0$ and $|v_n| > c$.
All three terms in $\LambMat$ are negative so that
\begin{equation}
    \IMinus = \text{diag}(1,\,1,\,1).
\end{equation}
With $v_n = -|v_n|$ we have $v_n - c = -(|v_n| + c)$ and $v_n + c = -(|v_n| - c)$, and
\begin{equation}
\absLambM = \text{diag}(|v_n - c|,\,|v_n|,\,|v_n+c|) = \text{diag}(|v_n| + c,\,|v_n|,\,|v_n| - c).
\end{equation}
The penalty variables are
\begin{equation}
    \Wminus = \frac{1}{2\sqrt{g}}\begin{pmatrix}
        \alpha g H - c v_n\\[0.1cm]
        \sqrt{2}\, c\, v_\tau\\[0.1cm]
        \alpha g H + c v_n
    \end{pmatrix}.
\end{equation}
We expand the first term in \eqref{app:commonCondition} and collect like terms to obtain
\begin{equation}
    \label{app:supercritTerm1}
    \text{\textcircled{1}}
    =
    \begin{pmatrix}
        (\alpha - 1) h v_n\\[0.1cm]
        \left(\frac{\alpha}{2} - 1\right) h v_1 v_n + (1 - 2\alpha)\frac{g h^2}{2} n_1 - \alpha g h b\, n_1\\[0.1cm]
        \left(\frac{\alpha}{2} - 1\right) h v_2 v_n + (1 - 2\alpha)\frac{g h^2}{2} n_2 - \alpha g h b\, n_2
    \end{pmatrix}
    -
    \statevec{F}_n.
\end{equation}
The pressure-like terms combine to
\begin{equation}
    (1 - 2\alpha)\frac{g h^2}{2} n_1 - \alpha g h b\, n_1 = \frac{g h^2}{2} n_1 - \alpha g h (h + b) n_1 = \frac{g h^2}{2} n_1 - \alpha g h H n_1.
\end{equation}

For the boundary data, the external state satisfies
\begin{equation}
    \absLambMExt = \text{diag}(|\vnext| + \cext,\, |\vnext|,\, |\vnext| - \cext),
\end{equation}
so that
\begin{equation}
    \Gvec = \sqrt{\absLambMExt}\WminusExt
    =
    \frac{1}{2\sqrt{g}}
    \begin{pmatrix}
        \sqrt{|\vnext| +\cext}\,(\alpha g\Hext - \cext\vnext)\\[0.1cm]
        \sqrt{2}\sqrt{|\vnext|}\,\cext\vtext\\[0.1cm]
        \sqrt{|\vnext| -\cext}\,(\alpha g\Hext + \cext\vnext)
    \end{pmatrix}.
\end{equation}
The geometric means are
\begin{equation}
\begin{aligned}
    \sqrt{\absLambM\,\absLambMExt}
    &=
    \text{diag}
    \left(
    \sqrt{(|v_n| + c)(|\vnext| + \cext)},\,\sqrt{|v_n|\,|\vnext|},\,\sqrt{(|v_n| - c)(|\vnext| - \cext)}
    \right)\\
    &=
    \text{diag}
    \left(
    \geo{\lambda_1},\,\geo{\lambda_2},\,\geo{\lambda_3}
    \right).
\end{aligned}
\end{equation}
With $m_{\ext}$ and $p_{\ext}$ from \eqref{app:mp} the second term from \eqref{app:commonCondition} becomes
\begin{equation}
    \label{app:supercritTerm2}
    \text{\textcircled{2}}
    =
    \frac{\geo{\lambda_1}}{2g}\, m_{\ext}
    \begin{pmatrix}
        \alpha\\[0.1cm]
        \frac{1}{2}(\alpha v_1 - 2cn_1)\\[0.1cm]
        \frac{1}{2}(\alpha v_2 - 2cn_2)
    \end{pmatrix}
    +
    \geo{\lambda_2}\geo{h}\vtext
    \begin{pmatrix}
        0\\[0.1cm]
        -n_2\\[0.1cm]
        n_1
    \end{pmatrix}
    +
    \frac{\geo{\lambda_3}}{2g}\, p_{\ext}
    \begin{pmatrix}
        \alpha\\[0.1cm]
        \frac{1}{2}(\alpha v_1 + 2cn_1)\\[0.1cm]
        \frac{1}{2}(\alpha v_2 + 2cn_2)
    \end{pmatrix}.
\end{equation}
The first two parts of \eqref{app:supercritTerm2} are identical to the subcritical inflow case.
The third part is new and its expansion with \eqref{app:id_geo} gives for the first component
\begin{equation}
    -\frac{\alpha}{2g}\geo{\lambda_3}\left(\alpha g\Hext + \cext\vnext\right)
    =
    -\frac{\alpha^2}{2}\geo{\lambda_3}\Hext - \frac{\alpha}{2g}\geo{\lambda_3}\cext\vnext,
\end{equation}
and for the second component
\begin{equation}
    \begin{aligned}
    -\frac{1}{4g}\geo{\lambda_3}\, p_{\ext}(\alpha v_1 + 2 c n_1)
    &=
    -\frac{\alpha^2}{4}\geo{\lambda_3} v_1\Hext
    - \frac{\alpha}{4g}\geo{\lambda_3}\cext v_1\vnext\\[0.1cm]
    &\quad - \frac{\alpha}{2}\geo{\lambda_3}\, c\,\Hext n_1
    - \frac{1}{2}\geo{\lambda_3}\geo{h}\vnext n_1.
    \end{aligned}
\end{equation}
Grouping the contributions of $\geo{\lambda_1}$ and $\geo{\lambda_3}$ into sums and differences and inserting into \eqref{app:commonCondition}, the terms that do not involve $\statevec{F}_n$ define the boundary flux \eqref{eq:supercrit-inflow}.

For consistency we set $\Uext = \Uvec$ such that $\lambda^{-} = \geo{\lambda_1} - \geo{\lambda_3} = 2c$, $\lambda^{+} = \geo{\lambda_1} + \geo{\lambda_3} = 2|v_n| = -2v_n$, $\geo{\lambda_2} = -v_n$, $\geo{h} = h$, and $\Hext = H$.
With \eqref{app:id_alpha} the first component becomes
\begin{equation}
    \statevec{F}^*_{n,1}(\Uvec,\Uvec)
    =
    (\alpha - 1) h v_n + \frac{\alpha}{g} c^2 v_n - 2 (\alpha - 1) h v_n
    = (\alpha - 1) h v_n + \alpha h v_n + 2(1 - \alpha) h v_n
    = h v_n.
\end{equation}
For the second component we have
\begin{equation}
    \begin{aligned}
    \statevec{F}^*_{n,2}(\Uvec,\Uvec)
    &=
    \left(\frac{\alpha}{2} - 1\right) h v_1 v_n + \frac{g h^2}{2} n_1 - \alpha g h H n_1
    - (\alpha - 1) h v_1 v_n + \frac{\alpha}{2g} c^2 v_1 v_n
    + \alpha c^2 H n_1 + h v_n^2 n_1 - h v_n v_\tau n_2\\[0.1cm]
    &= h v_1 v_n + \frac{g h^2}{2} n_1 + h v_n\left(v_n n_1 - v_\tau n_2 - v_1\right)
    = h v_1 v_n + \frac{g h^2}{2} n_1,
    \end{aligned}
\end{equation}
where we used \eqref{app:id_rot} in the last step.
The third component follows analogously.

\bibliographystyle{elsarticle-num}
\bibliography{references.bib}

\end{document}